\documentclass[11pt,a4paper]{article}
\usepackage{amsmath}
\usepackage{amssymb}
\usepackage{color}
\usepackage{amsthm}
\usepackage[ruled,linesnumbered]{algorithm2e}
\usepackage{hyperref}
\usepackage[margin=1.0in]{geometry}
\usepackage{epsfig,subfigure}

\newtheorem{thm}{Theorem}[section]

\newtheorem{cor}[thm]{Corollary}
\newtheorem{prop}[thm]{Proposition}

\newtheorem{rem}{Remark}

\newtheorem{lemma}[thm]{Lemma}

\numberwithin{rem}{section}

\def\C{\mathbb{C}}
\usepackage{epsfig}

\def\Z{\mathbb{Z}}
\def\T{\mathbb{T}}

\newcommand{\fe}{\mathrm{e}}

\newcommand{\tst}[1]{e^{#1 \partial_x^2}}

\allowdisplaybreaks[4]

\title{\Large\bf \vspace{-35pt} 
Resonance-preserving frequency-splitting method \\ 
for the nonlinear Schr\"odinger equation below ${\bf H^1}$\vspace{5pt}}
\author{ Jiachuan Cao \thanks{Institute for Applied and Numerical Mathematics, Karlsruhe Institute of Technology, Karlsruhe, Germany. E-mail: jiachuan.cao@kit.edu}
\and
Buyang Li\thanks{Department of Applied Mathematics, The Hong Kong Polytechnic University, Hong Kong. E-mail: buyang.li@polyu.edu.hk}  
\and
Yifei Wu \thanks{School of Mathematical Sciences, Nanjing Normal University; Key Laboratory of Jiangsu Provincial Universities of FDMTA; Ministry of Education Key Laboratory of NSLSCS, Nanjing, China.  E-mail: yerfmath@gmail.com}
\and
Fangyan Yao \thanks{Department of Applied Mathematics, The Hong Kong Polytechnic University, Hong Kong. E-mail: fangyan.yao@polyu.edu.hk}
}

\date{}

\newenvironment{Keywords}{ \par\vspace{0\baselineskip} \small\begin{quotation}\noindent\textbf{Keywords. }\ignorespaces }{ \end{quotation}\par\vspace{0\baselineskip} }

\newenvironment{MSCcodes}{ \par\vspace{0\baselineskip} \small\begin{quotation}\noindent\textbf{MSC codes. }\ignorespaces }{ \end{quotation}\par\vspace{0\baselineskip} }
\begin{document}

\setlength\abovedisplayskip{4pt}
\setlength\belowdisplayskip{4pt}

\maketitle

\begin{abstract} 

We introduce a \textit{resonance-preserving frequency-splitting (RFS) method} for the one dimensional cubic nonlinear Schrödinger equation with rough initial data below $H^1$. 
The method is built upon a continuous formulation of the numerical scheme, 
which bridges the discrete error analysis with PDE-based analytical tools 
from the theory of nonlinear dispersive equations.
The proposed method effectively addresses stability challenges associated with rough initial data in $H^\gamma$ with $\gamma \in (0, \frac{1}{2}]$, achieving a convergence order of $\frac{3}{2}\gamma - \epsilon$ for arbitrarily small $\epsilon > 0$. This significantly improves upon the state-of-the-art $\frac{\gamma}{2}$-order convergence of filtered splitting methods.
For initial data in $H^\gamma$ with $\gamma \in (\frac{1}{2}, 1]$, the scheme achieves a convergence order of $\frac{1}{2} + \frac{\gamma}{2} - \epsilon$ and recovers nearly first-order convergence for $\gamma = 1$. These findings demonstrate that the RFS method’s convergence rate can surpass the regularity index $\gamma$. The proposed method separates the evolution of low- and high-frequency components within the numerical scheme, and a fast algorithm is developed to reduce the computational cost of the full scheme to match that of the low-frequency part. Numerical experiments support the theoretical convergence rates and illustrate the efficiency of the proposed method across various regularity settings.

\end{abstract}


% REQUIRED

\section{Introduction}
This article concerns the numerical solution of the one-dimensional cubic nonlinear Schr\"odinger (NLS) equation on the torus $\mathbb{T}$:
\begin{equation}\label{model}
	\left\{\begin{aligned}
		& i\partial_tu(t,x)+\partial_{x}^2 u(t,x)
		= \lambda |u(t,x)|^2u(t,x),\quad t>0\,\,\,\mbox{and}\,\,\, x\in\T,\\
		&u(0,x)=u_0(x),
	\end{aligned}\right. 
\end{equation}
with rough initial value $u_0\in H^\gamma$ for $\gamma\in(0,1]$, where the parameter $ \lambda = \pm 1$ in \eqref{model} represents the  defocusing and focusing cases of the NLS equation, respectively. 
It is known that the NLS equation in \eqref{model} has a unique solution $u\in C([0,T]; H^\gamma)\cap L^4([0,T]; H^{\gamma,4})\cap L^6([0,T]; H^{\gamma-\epsilon,6})$, where $\epsilon$ can be arbitrarily small; see \cite{Bourgain1993GFA}.
% \begin{align*}
% \| \partial_x^\gamma u\|_{ L^4_{t,x}([0,T]\times \T)}
%   +    \| \partial_x^{\gamma-} u\|_{L^6_{t,x}([0,T]\times \T)}
%     \le C,
% \end{align*}
 
Numerous efforts have been devoted to developing efficient numerical methods for solving the NLS equation, including widely used approaches such as Lie splitting \cite{ESS2016JMAA, SZ2020EMMNA}, Strang splitting \cite{ESS2016JMAA, Lubich2008MC}, Crank-Nicolson methods \cite{Akrivis1993IJNA, HP2017MMMAS}, and exponential integrators \cite{CCO2008FCM, HO2010AN}. 
These classical time discretizations typically require at least  
$u\in C([0,T];H^{2m})$ for the numerical solutions to have $m$th-order convergence for some $m\ge 1$. 
For instance, the Lie splitting achieves first-order convergence in $L^2$ for $u\in C([0,T];H^{2})$, while Strang splitting methods requires $u\in C([0,T];H^{4})$ for second-order convergence; see the optimal-order error analysis in \cite{Ignat2011JDE,Lubich2008MC}. 
%In addition, Ignat proved the first-order convergence of the splitting method in $L^2$ for $H^2$-initial data in \cite{Ignat2011JDE}. 
Similarly, exponential integrators demand $u\in C([0,T];H^{2})$ for first-order convergence; see \cite{HO2010AN}.
%In the case of exponential integrators, first-order convergence also requires $u\in C([0,T];H^{2})$; see \cite{HO2010AN}. 
%Generally, achieving $k$-th order convergence in $L^2(\mathbb{T})$ with classical numerical methods requires $u \in C([0, T]; H^{2k}(\mathbb{T}))$ and consequently demands $u_0 \in H^{2k}(\mathbb{T})$.

In practical applications, 
rough initial data (e.g., discontinuous or noisy inputs) commonly arise due to measurement errors or physical phenomena like optical rouge waves in nonlinear optics \cite{AZ2015N,WRS2015PRL}.
%rough initial data are also frequently encountered due to noise or measurement, as illustrated in the field of nonlinear optics \cite{AZ2015N,WRS2015PRL}. 
The mismatch between the low regularity of practical scenarios and the smoothness requirements of classical numerical methods often results in a reduction in the convergence rate during computation. 
To address this gap, significant research efforts have recently focused on developing numerical approximations for rough solutions of the NLS equation and other nonlinear dispersive equations.
The corresponding numerical methods are widely referred to as low-regularity integrators nowadays. 
%The convergence of numerical approximations to rough solutions of the NLS equation, with rough initial data in $H^\gamma$ for $\gamma\in(0,2)$ was only addressed recently

Low-regularity integrators for nonlinear dispersive equations were initially introduced in \cite{HS2017NM} for the KdV equation and in \cite{OS2018FCM} for the NLS equation, and have subsequently been developed in \cite{BS2022FMP,CLL2023IJNA,FMS,KOS2019SJNA,OWY2022ACDM,WY2021MC}. 
These works mainly address the approximation of solutions with regularity above $C([0,T];H^{\frac{d}{2}})$ in $d$-dimensional domains, relying on resonance analysis and energy techniques. 
For the NLS equation, the low-regularity integrator proposed in \cite{OS2018FCM} achieves first-order convergence in $H^\gamma$ under condition $u\in C([0,T];H^{\gamma+1})$  when $\gamma > \frac{d}{2}$. 
In the one-dimensional case, another low-regularity integrator was proposed in \cite{WY2021MC}, which achieves first-order convergence in $H^\gamma$ under milder condition $u\in C([0,T];H^{\gamma})$ for $\gamma > \frac32$. 
A fully discrete low-regularity integrator was constructed in \cite{LW2021NM} 
with almost first-order convergence in $L^2$ under condition $u\in C([0,T];H^{1})$.
This was subsequently extended to the Neumann boundary condition in \cite{BLW2022IJNA}.
%
%To account for spatial discretization errors, fully discrete schemes have been developed. Li and Wu \cite{LW2021NM} proposed fully discrete low-regularity integrators for $H^1(\mathbb{T})$ solutions, achieving almost first-order convergence in both time and space. 
For approximating solutions below $C([0,T];H^{1})$, a low-regularity integrator was proposed in \cite{OY2022JSC} with convergence order $\frac{3}{2}\gamma-\frac{1}{2}-\epsilon$ under condition $u\in C([0,T];H^{\gamma})$ for $\gamma\in(\frac{1}{2}, 1]$, where $ \epsilon>0$ is arbitrarily small. 
For notational simplicity, we omit $ \epsilon$ throughout the paper and write $A\pm$ to denote $A\pm \epsilon$ for $A\in \mathbb{R}$.
In the case $\gamma=1$, this method recovers the almost first-order convergence obtained in \cite{LW2021NM}. 
%For simplicity of notation, 
%we omit the explicit appearance of $ \epsilon$ 
%we write $A\pm$ to denote $A\pm \epsilon$ for an arbitrarily small $ \epsilon>0$ and $A\in \mathbb{R}$ throughout the paper.

Higher-order low-regularity integrators have also been developed in the meantime. 
For example, the method proposed in \cite{KOS2019SJNA} achieves second-order convergence in $H^\gamma$ under the condition $u\in C([0,T];H^{\gamma+2})$ in one dimension (and requires the stronger condition $u\in C([0,T];H^{\gamma+3})$ in higher dimensions). 
In subsequent work \cite{BS2022FMP,OWY2022ACDM}, the regularity requirement for second-order convergence in higher dimensions was relaxed to \( u \in C([0,T]; H^{\gamma+2}) \). 
In the one-dimensional case, a new low-regularity integrator was constructed in \cite{CLL2023IJNA} with second-order convergence in $L^2$ under condition $u\in C([0,T];H^{\frac53})$. 
Moreover, when \( u \in C([0,T]; H^1) \), this method automatically recovers the nearly first-order convergence in \( L^2 \) obtained in \cite{LW2021NM,OY2022JSC}.
%The regularity requirements $u\in C(0,T;H^{1})$ and $u\in C(0,T;H^{\frac53})$ are the by far weakest conditions for first- and second-order convergence of numerical solutions in $L^2$, respectively. 

The problem becomes significantly more challenging when the initial data lie below $H^{\frac12}$. 
The difficulty can be reflected by the following estimates of the nonlinear term in one dimension:
$$ \| |u|^2u\|_{L^2} \lesssim \| u\|_{H^{\frac12+}}^2 \| u\|_{L^2} , $$
which typically necessitates that $u\in C([0,T];H^{\frac12+})$ to ensure stability via energy-based techniques. 
This poses a major obstacle for initial data in $H^{\gamma}$ with $\gamma\in(0,\frac12]$. 
To tackle the convergence issue of numerical approximations for solutions below $H^{\frac12}$, novel techniques employing discrete Bourgain spaces were developed in \cite{ORS2021MC,ORS2022JEMS} and \cite{JOR+2023} for the one- and two-dimensional NLS equations, respectively. 
Leveraging the discrete Bourgain estimates, filtered low-regularity integrators were constructed in \cite{ORS2021MC,ORS2022JEMS}, achieving convergence order $\frac{\gamma}{2}$ in $L^2$ for $u\in C([0,T];H^{\gamma})$ with $\gamma\in(0,\frac14]$;
moreover, this order improves continuously from $\frac \gamma2$ to $\frac58 \gamma$ as $\gamma$ increases from $\frac14$ to $\frac12$. 
More recently, another framework of stability analysis was proposed in \cite{Wu2022},
based on a Strichartz-type norm, namely the $ \| \cdot\|_{E( \epsilon)}$ norm, defined by 
\begin{align*} 
    \|f\|_{E(\epsilon)([0,T]\times \T)}=\|f\|_{L^\infty_t L^2_x\cap L^4_{t,x}([0,T]\times \T)}
     +\|J^{-\epsilon}f\|_{L^6_{t,x}([0,T]\times \T)},\quad \epsilon>0,
\end{align*}
and incorporating the continuation argument developed in \cite{LW2022}, to resolve the stability issue.
Within this framework, a modified splitting method was introduced in \cite{Wu2022} which attains a convergence order of $\frac{4\gamma}{4+\gamma}$ in $L^2$ for initial data in $H^\gamma$ with $\gamma\in (0,1]$. 

In summary, in a series of articles published in recent years, higher-order convergent methods have been developed under lower regularity conditions. 
In particular, the convergence order of numerical methods can approach $\gamma$ (but remains slightly below $\gamma$) when $\gamma$ is small, as shown in \cite{Wu2022}. 
A natural but challenging question is whether the convergence order can be further improved to exceed $\gamma$ for rough solutions in $H^\gamma$ with $\gamma\in(0,1]$,
thereby achieving even greater accuracy in the numerical approximations of such low-regularity solutions? 

In this paper, we provide a positive answer to the aforementioned question by developing a novel technique that splits the solution into low- and high-frequency components, which evolve in an almost decoupled manner within the numerical scheme.
Unlike previous approaches that discard all high-frequency contributions, our method retains all resonance terms in the high-frequency part to enhance the convergence rate.
We refer to this approach as the {\it resonance-preserving frequency-splitting (RFS)} method.
In addition, our approach relies on the {continuous formulation of the numerical scheme} 
first introduced in \cite{LW2022} for the KdV equation, 
which reformulates the time-discrete numerical scheme 
into a continuous-in-time representation 
and thereby embeds the error analysis 
into the framework of continuous PDEs. 
More precisely, the resulting continuous equation can be viewed 
as a perturbation of the original Schrödinger equation, 
allowing us to employ perturbation arguments 
along with other analytical tools from dispersive PDE theory, 
including Strichartz estimates and integration by parts, 
in both the stability analysis and the resonance-based approximation, 
ultimately pushing the convergence order beyond~$\gamma$.
%{\color{blue}In addition, our approach relies on the \emph{continuous formulation} 
%first introduced in \cite{LW2022} for KdV equation, 
%which reformulates the time-discrete numerical scheme 
%into a continuous-in-time representation 
%and thereby embeds the error analysis 
%into the framework of continuous PDEs. 
%This enables us to apply analytical tools from dispersive PDE theory 
%--- including Strichartz estimates and integration by parts --- 
%to both the stability analysis and the resonance-based approximation, 
%ultimately pushing the convergence order beyond~$\gamma$.}
Specifically, the proposed scheme achieves a convergence order of $\frac{1}{2} + \frac{\gamma}{2}-$ for $\gamma \in (\frac{1}{2}, 1]$, thereby recovering the near first-order convergence for $\gamma = 1$ established in previous works, and improving the rate for other values of $\gamma$ in this range.
More importantly, for very low regularity $\gamma \in (0, \frac{1}{2}]$, our method attains a convergence order of $\frac{3}{2}\gamma-$, which significantly outperforms existing methods that only achieve an order of $\frac{\gamma}{2}$.
Notably, in the entire range $\gamma \in (0, 1)$, our method yields a convergence rate exceeding the regularity $\gamma$, marking a substantial improvement over all known approaches.
%In this paper, we provide a positive answer to the aforementioned question by developing novel techniques that facilitate the construction of a {\it filtered frequency decomposition (FFD)  low-regularity integrator} with enhanced convergence rates, surpassing the order barrier $\gamma$. 
%Specifically, we construct an FFD method for the one-dimensional periodic NLS equation 
%that attains a convergence order of $\frac{3\gamma}{2}-$ for initial data in $H^\gamma$ with $\gamma\in(0,\frac12]$, 
%and a convergence order of $\frac{1}{2}+\frac{\gamma}{2}-$ for  $\gamma\in (\frac12,1]$. 
%Notably, the convergence order is higher than the regularity order $\gamma$ when $\gamma\in (0,1)$. 
%In the case $\gamma=1$, the proposed method recovers the almost first-order convergence in $L^2$ obtained in \cite{LW2021NM,OY2022JSC,CLL2023IJNA}, which is the by far best convergence order under condition $u\in C([0,T];H^1)$. 

%In this paper, we develop novel techniques that enable the construction of a low-regularity integrator with faster convergence, surpassing the order barrier $\gamma$. 

Our methodology is briefly outlined below. 
As with all the low-regularity integrators, we begin by introducing the twisted solution $v(t) = \tst{-it} u(t)$ and apply the Duhamel formula in combination with the filtering technique.
This yields the following expression of the twisted solution:
\begin{align}\label{eq001}
v(t_{n}+\sigma) &=v(t_n) 
        - i \mathcal{F}^{-1} \sum_{k = k_1+k_2+k_3}
       \int_{t_n}^{t_{n}+ \sigma} e^{is \phi}
\widehat {\bar \Pi_{\tau}v}(k_1,s)
\widehat {\Pi_{\tau}v}(k_2,s)
\widehat {\Pi_{\tau}v}(k_3,s)ds+ \mathcal{R},
\end{align}
where $\Pi_\tau$ denotes the low-frequency filter (see \eqref{defPitau} for its definition), 
and the phase function $\phi$ is given by:
\begin{align*}
    \phi=k^2+k_1^2-k_2^2-k_3^2 = 2(k_1+k_2)(k_1+k_3). 
\end{align*}
The high-frequency remainder, denoted by $ \mathcal{R}$, can be written as an oscillatory integral with phase $s \phi$ (we refer to \eqref{subs1}--\eqref{phi} for its specific expression). 
By the stationary phase principle, contributions from regions with rapidly oscillating phases tend to cancel,
while regions near the stationary phase, where $\phi=0$ in this case, dominate the integral; see, e.g., \cite[Section 4]{Murray1984}. 
From an analytical perspective, integration by parts can be applied when $ \phi \not= 0$,
showing that such terms contribute only higher-order errors, as demonstrated in Lemma~\ref{R*}.
%The terms that cannot be reduced via integration by parts are referred to as the resonance terms, 
The terms for which this procedure fails are referred to as the resonance terms; in our setting, this corresponds to the case $ \phi = 0$.
Motivated by this, we do not discard $ \mathcal{R}$ (which would otherwise yield an error of $ \|\mathcal{R}\|_{L^2}\sim \tau^{\frac \gamma2}$) but preserve all the resonance terms involving low-frequency parts to improve the overall convergence rate.
Specifically, we derive the following approximation:
\begin{equation}\label{phi0expr}
\mathcal{R} = -2i\tau \Pi_0(| P_{>N_{\tau}} v(t_n)|^2) \Pi_{\tau} v(t_n) 
-2i\tau \Pi_0(|\Pi_{\tau}v(t_n)|^2) P_{>{N_\tau}} v(t_n) + \widetilde{\mathcal{R}},
\quad {\rm with}\ N_\tau=\tau^{-\frac12},
\end{equation}
where $ \widetilde{\mathcal{R}}$ is reduced to $\tau^{\frac32 \gamma-}$ for $ \gamma\in(0,\frac12]$,
as is rigorously established in Lemma~\ref{R*} under both the $L_t^\infty L_x^2$ norm and the strichartz-type $ \| \cdot\|_{E}$ norm.

%In addition to the high-frequency part, accurate approximation of the low-frequency part in \eqref{eq001} is crucial. 
%To this end, we expand the phase function in \eqref{eq001} by decomposing the exponential function as
%\begin{align*}
%    e^{is\phi}= e^{2is(kk_1+k_2k_3)}
%      = e^{2iskk_1}+e^{2isk_2k_3}-1
%        +(e^{2iskk_1}-1)(e^{2isk_2k_3}-1),
%\end{align*}
%which is consistent with previous approaches in \cite{KOS2019SJNA, LW2021NM,OY2022JSC} and the references therein.

From the perspective of error analysis, the stability issue can be addressed by employing the $ \| \cdot\|_E$ norm. 
Nevertheless, two key challenges remain. 
The first concerns the approximation of the low-frequency part in \eqref{eq001}, which relies on expanding the phase function by decomposing the exponential function as
\begin{align*}
    e^{is\phi}= e^{2is(kk_1+k_2k_3)}
      = e^{2iskk_1}+e^{2isk_2k_3}-1
        +(e^{2iskk_1}-1)(e^{2isk_2k_3}-1),
\end{align*}
This treatment is consistent with the approaches in \cite{KOS2019SJNA, LW2021NM,OY2022JSC}.
However, in our setting, it remains to be shown whether the low-frequency approximation can achieve the desired order $ \mathcal{O}(\tau^{\frac32\gamma})$ in this stronger $ \| \cdot\|_E$ norm for $ \gamma\in(0,\frac12]$. 
This challenge is overcome by applying 
an extended multiplier theorem in Lemma~\ref{T} to estimate the Strichartz-type norm.
%, which ensures that the low-frequency contribution attains the same convergence order as the high-frequency term in \eqref{phi0expr}. 

The second challenge concerns the full discretization and its fast algorithm. 
In a fully discrete scheme, the initial data must be truncated 
at a cutoff \( N_* \) (defined in~\eqref{chN*}), which is much larger than $N_ \tau$ to ensure that the initial truncation error remains comparable to the time discretization error $ \mathcal{O}(\tau^{\frac32\gamma})$. 
Consequently, the high-frequency projection $P_{>{N_ \tau}}$ in \eqref{phi0expr} is replaced by the practical approximation $P_{>{N_ \tau}}P_{\le N_*}$ in the full discretization. 
However, applying such high-frequency projection at every time step introduces significant efficiency issues, for example, increasing the computational cost from $ \tau^{-1}N_ \tau$ to $ \tau^{-1} N_*$.
To address this, we draw inspiration from the modified splitting scheme proposed in~\cite{Wu2022}, where the high-frequency component evolves independently.
Similarly, \cite{CLLY2024} proposed a method for recovering the high-frequency component directly from the initial data (without repeated time stepping) for the nonlinear wave equation. 
Such decoupling of high- and low- frequency dynamics plays a crucial role in improving the convergence rate without significantly increasing computational cost. 
In our setting, however, complete separation is not available due to the more intricate coupling between high- and low-frequencies in~\eqref{phi0expr}.
Nevertheless, a closer look at \eqref{phi0expr} reveals that the coupling depends only on the masses of the respective frequency components, rather than on their detailed profiles.
Motivated by this observation, we design a fast algorithm that tracks the evolution of the relevant mass quantities, enabling the high-frequency component to be computed only once, as summarized in Algorithm~\ref{Alg1}. 
This discretization strategy strikes a balance between accuracy and efficiency, 
achieving a higher convergence rate without incurring significant additional computational cost.

The rest of this paper is organized as follows. 
In Section 2, we introduce the necessary notations and
present the semidiscrete and fully discrete schemes 
together with the convergence theorem, which constitutes the main result of this work. 
Section 3 collects several key tools and lemmas, including Strichartz estimates and the boundedness of multipliers. 
In Section 4, we focus on the construction of the numerical scheme based on the low- and high-frequency decompositions. Section 5 and 6 establish the convergence result using the  perturbation and bootstrap arguments. 
Finally, in Section 7, we present numerical experiments to validate the theoretical findings.

\section{Notation and main results}

In this section, we present the basic notation and the main results of this article. 

\subsection{Notation}\label{section:notation}
We denote by $\langle \cdot,\cdot\rangle$ and $\|\cdot\|_{L^2}$ the inner product and norm of $L^2=L^2(\T)$, respectively. 
Specifically,  
$$
\langle f,g \rangle=\int_\T f(x) \overline{g(x)}\,dx \quad\mbox{and}\quad 
\|f\|_{L^2}=\sqrt{\langle f,f \rangle}
\qquad\mbox{for}\,\,\, f, g\in L^2. 
$$
The Fourier transform of a function $f$ on the periodic domain $\T$ is defined by
$
\hat{f}_k=\frac{1}{2 \pi}\int_{\T} f( x )e^{- i   kx }\,d x,
$
for $k\in \Z$.
The inverse Fourier transform is given by  
$
\big(\mathcal{F}^{-1}\hat{f}_k\big)(x)=\sum_{k\in \Z} e^{ i  xk} \hat{f}_k.
$
The following Plancherel and convolution properties of the Fourier transform are well known: 
\begin{align*}
\begin{aligned}
	\|f\|_{L^2(\T)}^2
	&= 2 \pi\sum\limits_{k\in \Z}\big|\hat{f_k}\big|^2
	\quad\mbox{and}\quad 
	\widehat{(fg)}_k &=\sum\limits_{k=k_1+k_2}
	\hat{f}_{k_1}\hat{g}_{k_2} && \mbox{for}\,\,\, f, g\in L^2 .
\end{aligned}
\end{align*}
By using the Fourier transform, one can define the following equivalent norm for the Sobolev space $H^s=H^s(\mathbb{T})$:
$$
\big\|f\big\|_{H^s}^2=
\big\|J^sf\big\|_{L^2}^2
=2 \pi\sum_{k\in \Z}(1+ k ^2)^s |\hat{f}_k|^2
\quad\mbox{with operator}\,\,\, J^s:=(1-\partial_{x}^2)^\frac s2.
$$
For any $1\leq p, q\leq \infty$ and $I\subset [0,\infty]$, we define the space $$L^q_t L^p_x(I\times \T)
=\Big\{u\,\big|\,\,I\rightarrow L^p(\T),
\big\|\|u(t)\|_{L^p(\T)}\big\|_{L^q(I)} <\infty\Big\}$$
with 
\begin{align*}
\|u\|_{L^q_t L^p_x(I\times \T)}=\big\|\|u(t,\cdot)\|_{L^p(\T)}\big\|_{L^q_t(I)}.
\end{align*}
In the case $p=q$, we also denote $L^q_t L^p_x(I\times \T)$ by $L^p_{t,x}(I\times \T)$. 
The space $L^\infty_t H^\gamma_x(I\times \T)$ is defined analogously. 

For convenience of notation, 
we introduce the zero-mode operator 
$$
\Pi_0f=\hat f_0=\frac{1}{2 \pi}\int_\T f(x)\,dx.
$$
For any positive integer $N$, we denote by
$P_{\le N}$ and $P_{>N}$ 
the projection operators defined by
\begin{align*}
(\widehat{ P_{\le N} f})_k
= \left\{\begin{aligned}
& \hat f_k
 &\quad \mbox{if  }  |k|\leq N,\\
 &0 &\quad \mbox{if  }  |k|>N;
 \end{aligned}\right.
 \qquad
( \widehat{ P_{>N} f})_k
= \left\{\begin{aligned}
& \hat f_k
 &\quad \mbox{if  }  |k|> N,\\
 &0 &\quad \mbox{if  }  |k|\leq N.
 \end{aligned}\right.
\end{align*}
We can similarly define $P_{<N}$ and $P_{\ge N}$. 
In particular, when $N=\tau^{-\frac12}$, we denote the low- and high- frequency projection operators by
\begin{align}\label{defPitau}
\Pi_\tau
=P_{\le \tau^{-1/2}},
\qquad P_{>N_\tau}=P_{> \tau^{-1/2}}.
\end{align}
Given a sequence $(a_n)_{n \in \mathbb{Z}}$, we define its $l^p_n$ norm as 
\begin{equation*}
    \|a_n\|_{l^p_n}  = \big(\sum_{n\in \mathbb{Z}} |a_n|^p\big)^{\frac1p}.
\end{equation*}
We write $A\lesssim B$ or $B\gtrsim A$ to indicate that
there exists a positive constant $C$ such that $A\leq CB$, where $C>0$ may vary at each instant but is always independent of $ \tau$, $N$ and $n$. 
Further, we write $A\sim B$ to mean $A\lesssim B\lesssim A$.

\subsection{Semidiscrete RFS method and its convergence}
In this section, we present a temporally semidiscrete RFS method for the NLS equation given in \eqref{model}, 
together with an error estimate for the scheme. 
The detailed derivation of the scheme will be provided in Section \ref{sec:4-1}. 
A fully discrete scheme, which includes a truncation of the initial value in the Fourier space and a fast algorithm, will be introduced in the next subsection. 

%To introduce the semidiscrete scheme, we begin with some necessary notations. 
Let $t_n=n\tau$ for $n=0,1,\dots, L_0$ denote the sequence of time grid points in $[0,T]$ with uniform step size $\tau=T/L_0$. 
Let $u^n$ be the numerical solution at time $t=t_n$.
The initial value is chosen to be the exact initial data, i.e., $u^0 = u_0$. 
The temporally semidiscrete scheme is then given by:
\begin{align}\label{def:LRI-1ord}
    u^{n+1}=(1-2i\tau \lambda\Pi_0(|\Pi_{\tau} u^n|^2))\tst{i\tau} P_{>N_{\tau}}u^n
     +(1-2i\tau \lambda\Pi_0(|P_{>N_{\tau}} u^n|^2))\tst{i\tau}\Pi_\tau u^n+\lambda\Psi(\Pi_\tau u^n),
\end{align}
where $\Pi_\tau$ and $P_{>N_{\tau}}$ are defined in \eqref{defPitau} and
\begin{align}\label{psi}
	\Psi(f)
	&= \frac12 \partial_x^{-1} 
	\Big[ \big(\fe^{-i\tau\partial_x^2} \partial_x^{-1}
        \bar f\big)
	\cdot \fe^{i\tau\partial_x^2} f^2  \Big]
	-\frac12\fe^{i\tau\partial_x^2} \partial_x^{-1}
	\Big[ \partial_x^{-1} \bar f\cdot f^2  \Big]\notag\\
	&\qquad -i\tau \Pi_0\Big[ |f|^2 f \Big]
	-i\tau\Big[
	\fe^{i\tau\partial_x^2} \big( f^2\big)
	- \Pi_0\big( f^2\big)\Big]
	\cdot  \Pi_0( \bar f)\notag\\
	&\qquad+\frac12 \fe^{i\tau\partial_x^2}  
	\Big[ \bar f
	\cdot \fe^{-i\tau\partial_x^2}
	\big(\fe^{i\tau\partial_x^2}
	\partial_x^{-1}  f\big)^2\Big]
	-\frac12 \fe^{i\tau\partial_x^2}  
	\Big[\bar f\cdot
	\big(\partial_x^{-1} f\big)^2\Big]\notag\\
	&\qquad+i\tau\fe^{i\tau\partial_x^2}  
	\big(| f|^2 f\big)
	-2i\tau\fe^{i\tau\partial_x^2} \big(| f|^2\big)
	\cdot  \Pi_0(f)
	+i\tau\fe^{i\tau\partial_x^2} {\bar f}
	\cdot \big( \Pi_0(f))^2\notag.
\end{align}
We now present the convergence theorem of the proposed semidiscrete RFS method. The proof of this theorem is presented in Section \ref{sec:proofthm}.
\begin{thm}\label{thm:convergence}
For any given $T>0$ and initial data $u_0\in H^\gamma$ with $\gamma\in(0,1]$,
let $u\in C([0,T]; H^\gamma)\cap L^4([0,T]; H^{\gamma,4})\cap L^6([0,T]; H^{\gamma-\epsilon,6})$ 
denote the unique solution of \eqref{model}, and 
let $u^n$, $n=1,\dots,L_0$, denote the numerical solution 
defined by \eqref{def:LRI-1ord}. 
Then there exist constants $\tau_0$ and $C>0$ such that for all $\tau\leq\tau_0$, the following error estimates hold: 
 \begin{enumerate}
     \item [(1)] If $0<\gamma\le \frac12$, then
 \begin{equation*}
		\|u(t_n,\cdot)-u^n\|_{L^2}
  \leq C\tau^{\frac32\gamma-}, \quad 0\leq n\tau \leq T;
	\end{equation*}
\item [(2)] If $\frac12<\gamma\le 1$, then
 \begin{equation*}
		\|u(t_n,\cdot)-u^n\|_{L^2}
  \leq C\tau^{\frac12+\frac{\gamma}{2}-}, \quad 0\leq n\tau \leq T,
	\end{equation*}
\end{enumerate}
	where the constants $\tau_0$ and $C$ depend only on $\|u_0\|_{H^{\gamma}(\T)}$ and $T$.
\end{thm}
\begin{rem}\upshape 
    In the case $\gamma\in(0,1]$, the scheme proposed in \eqref{def:LRI-1ord} achieves a higher order of convergence than other available schemes. 
When $\gamma=1$, the scheme exhibits first-order convergence, consistent with the results obtained in \cite{LW2021NM,OY2022JSC}. 
\end{rem}

\subsection{Fully discrete RFS method and fast algorithm}\label{subsec:fully_discrete}
The fully discrete RFS method employs the same recursive formula as the semidiscrete scheme \eqref{def:LRI-1ord}. 
The key difference lies in the truncation of the initial value, 
which is chosen as $u^0 = P_{\le N_*} u_0$, where
\begin{equation}
    \label{chN*}
N_* = 
\begin{cases}
    \mathcal{O}(\tau^{-\frac{3}{2}}) &\mbox{for}\,\,\, \gamma\in (0,\frac12),\\
    \mathcal{O}(\tau^{-\frac{1}{2}-\frac{1}{2\gamma}}) &\mbox{for}\,\,\, \gamma \in [\frac12,1].
\end{cases}
\end{equation}
This choice is motivated by the observation that approximating  $u_0\in H^{\gamma}(\T)$ by $P_{\le N_*}u_0$ results in a truncation error of order $N_*^{-\gamma}$. 
The selection in \eqref{chN*} balances this truncation error with the error estimate stated in Theorem \ref{thm:convergence},
ensuring that the numerical solution of the fully discrete scheme achieves the same error bounds.
This is formally stated in the following theorem.
\begin{thm}\label{fullydiscrete}
Let $T>0$ be given, 
and let the initial data satisfy $u_0\in H^\gamma$ with 
$\gamma\in(0,1]$.
Let $u\in C([0,T]; H^\gamma)\cap L^4([0,T]; H^{\gamma,4})\cap L^6([0,T]; H^{\gamma-\epsilon,6})$ 
denote the unique solution of \eqref{model}, and 
let $u^n$ for $n=1,\dots,L_0$ be the numerical solution defined by \eqref{def:LRI-1ord} with the initial value $u^0=P_{\le N_*} u_0$, where $N_*$ is given in \eqref{chN*}.  
Then there exist constants $\tau_0$ and $C>0$ such that for all step sizes $\tau\leq\tau_0$, the following error estimates hold: 
 \begin{enumerate}
     \item [(1)] If $0<\gamma\le \frac12$, then
 \begin{equation*}
		\|u(t_n,\cdot)-u^n\|_{L^2}
  \leq C\tau^{\frac32\gamma-}, \quad 0\leq n\tau \leq T;
	\end{equation*}
\item [(2)] If $\frac12<\gamma\le 1$, then
 \begin{equation*}
		\|u(t_n,\cdot)-u^n\|_{L^2}
  \leq C\tau^{\frac12+\frac{\gamma}{2}-}, \quad 0\leq n\tau \leq T,
	\end{equation*}
\end{enumerate}
	where the constants $\tau_0$ and $C$ depend only on $\|u_0\|_{H^{\gamma}(\T)}$ and $T$.
\end{thm}

From a computational perspective, choosing $N_*$ as defined in \eqref{chN*} results in expensive computational cost. 
This is mainly due to the presence of $P_{>N_{\tau}}$ in the first term of \eqref{def:LRI-1ord}. 
Even when using the fast Fourier transform, the computational cost for this term over all time steps is of order $N_*\log(N_*) \tau^{-1}$. This necessitates the development of a fast algorithm. 

To address this concern, we make the following observation regarding the scheme in \eqref{def:LRI-1ord}. 
Among the three terms on the right-hand side of \eqref{def:LRI-1ord}, 
only the $\Psi$ function contributes to the interaction between the high- and low-frequency components. More precisely, due to the cubic nonlinearity, 
$\Psi$ maps functions with frequencies below $\tau^{-\frac{1}{2}}$ to frequencies that are within $3\tau^{-\frac{1}{2}}$. 
This structure can be fully exploited to compute the high-frequency part only once, thereby eliminating the factor of $\tau^{-1}$ in the overall cost. 
As a result, the total computational cost is reduced to 
$\mathcal{O}(N_*\log(N_*)+\tau^{-\frac{3}{2}})$, which is comparable to that of the low-frequency part.
To achieve this improvement, 
we introduce additional frequency splits defined by:
\begin{align*}
    P_{\le3N_\tau} &= P_{\le 3\tau^{-1/2}}, \quad
    P_{>3N_\tau} = P_{>3\tau^{-1/2}}, \quad
    P_{(N_\tau,3N_\tau]} = P_{ >N_\tau}P_{\le 3N_\tau}.
 %   =P_{>\tau^{-1/2}} P_{\le 3\tau^{-1/2}}.
\end{align*}
We reformulate \eqref{def:LRI-1ord} as follows:
\begin{align}
    \label{HQ1}
    P_{>3N_\tau}u^{n+1} &= (1-2i\tau \Pi_0(|\Pi_{\tau} u^n|^2))\tst{i\tau}P_{>3N_\tau}u^n, \\
    P_{\le 3N_\tau}u^{n+1} &= (1-2i\tau (\Pi_0(|P_{>3N_\tau} u^n|^2+ |P_{(N_\tau,3N_\tau]} u^n|^2)))\tst{i\tau}\Pi_\tau u^n \nonumber\notag\\
    &\qquad + (1-2i\tau \Pi_0(|\Pi_{\tau} u^n|^2))\tst{i\tau}P_{(N_\tau,3N_\tau]} u^n +\Psi(\Pi_\tau u^n)\notag.
\end{align}
Using \eqref{HQ1}, we obtain 
\begin{equation}
    \label{HQ3}
    \Pi_0(|P_{>3N_\tau}u^{n+1}|^2) = |1-2i\tau \Pi_0(|\Pi_{\tau} u^n|^2)|^2\Pi_0(|P_{>3N_\tau}u^{n}|^2).
\end{equation}
This leads to the following fast algorithm. 

\begin{algorithm}[H]
  \SetAlgoLined
  initialization $\tau, T, N_*, u_0$\;
  $u^0 \leftarrow P_{\le N_*} u_0$\;
  $M_* \leftarrow \Pi_0(|P_{>3N_\tau} u^{0}|^2)$\;
  $u_* \leftarrow P_{\le 3N_\tau} u^0$\;
  $c\leftarrow 1$\;
  \For{$n\leftarrow 1$ \KwTo $T/\tau$}{
    $m_\tau\leftarrow \Pi_0(|\Pi_{\tau} u_*|^2)$\;
    $m_*\leftarrow \Pi_0(|P_{(N_\tau,3N_\tau]}  u_*|^2)$\;
    $u_*\leftarrow
    (1-2i\tau (M_*+ m_*))\tst{i\tau}\Pi_\tau u_* 
    + (1-2i\tau m_\tau)\tst{i\tau}P_{(N_\tau,3N_\tau]} u_*
    +\Psi(\Pi_\tau u_*)$\;
    $M_* \leftarrow |1+4\tau^2m_\tau^2|M_*$\;
    $c\leftarrow c*(1-2i\tau m_\tau)$\;
    }
  $u \leftarrow u_* + c e^{iT\partial_x^2} P_{>3N_\tau} u^0$\;
  \caption{}
  \label{Alg1}
\end{algorithm}

\section{Technical tools}
In this section, we present several technical lemmas that are crucial for the proof of Theorem \ref{thm:convergence}. 
The first lemma concerns Bernstein's inequalities in the $L^p$ norm; a detailed proof can be found in \cite[Theorem 2.2 and pp. 22]{Guo1998}.

\begin{lemma}[Bernstein's inequality]\label{bound}
Let $f$ be a function such that $J^\gamma f\in L^p$ for some $\gamma\ge0$ and $1<p<\infty$.
Then the following results hold:
\begin{align}\label{lem31-0}
 \|P_{\le N}J^\gamma f\|_{L^p}
\lesssim
N^{\gamma}
\| f\|_{L^p},\qquad
\|P_{> N} f\|_{L^p}
\lesssim
N^{-\gamma}
\|J^{\gamma}  f\|_{L^p}.
\end{align}
In the case $\gamma=0$, the projection operators $P_{\le N}$ and $P_{>N}$ are both bounded on $L^p$, i.e., 
 \begin{align*}
\|P_{\le N}f\|_{L^p}\lesssim\|f\|_{L^p},\qquad
\|P_{>N}f\|_{L^p}\lesssim\|f\|_{L^p}.
\end{align*}
Moreover, 
\begin{align}\label{lem31}
\| P_{\le N}f\|_{L^q} \lesssim N^{\frac1p-\frac1q} \| P_{\le N}f\|_{L^p}
\quad\mbox{for}\,\,\, 1\le p\le q\le \infty. 
\end{align}
\end{lemma}

\begin{lemma}[The Kato--Ponce inequality, \cite{KP1988CPAM}]\label{lem:kato-Ponce} The following estimates hold: 
\begin{itemize}
  \item[(i)]
$\|J^\gamma (fg)\|_{L^2}\lesssim \|f\|_{H^\gamma}\|g\|_{H^{\gamma}}$
for $f,g\in H^{\gamma}$ and  $ \gamma>\frac 12$. 
  \item[(ii)]
$
\|J^\gamma (fg)\|_{L^2}\lesssim 
\| J^ \gamma f\|_{L^{p_1}} \| g\|_{L^{p_2}} + 
\| f\|_{L^{p_3}} \| J^ \gamma g\|_{L^{p_4}} 
$
for $\frac{1}{p_1} + \frac{1}{p_2} = \frac{1}{p_3} + \frac{1}{p_4} = \frac{1}{2}$ and $\gamma\ge 0$.  

\end{itemize}
\end{lemma}

We recall the strichartz estimates and global well-posedness result on the one-dimensional torus. 
\begin{lemma}\label{stri}
For any $\epsilon>0$ and $\sigma\in[0,1]$, 
there exists a positive constant 
$C>0$, depending only on $\epsilon$, such that the following
estimates hold:
\begin{itemize}
    \item [(i)] For $f \in L^2(\mathbb{T})$, 
$$
\left\|\mathrm{e}^{i t \partial_x^2} f\right\|_{L_t^{\infty} L_x^2([0,\sigma]\times\T)}+\left\|\mathrm{e}^{i t \partial_x^2} f\right\|_{L_{t, x}^4([0,\sigma]\times\T)}+\left\|J^{-\epsilon} \mathrm{e}^{i t \partial_x^2} f\right\|_{L_{t, x}^6([0,\sigma]\times\T)} \leq C\|f\|_{L^2} .
$$
\item [(ii)] For $F \in L_{t, x}^{\frac{4}{3}}([0,\sigma] \times \mathbb{T})$, 
$$ 
\left\| \int_0^t \mathrm{e}^{i(t-s) \partial_x^2} F(s) d s\right\|_{L_t^{\infty} L_x^2 \cap L_{t, x}^4([0,\sigma]\times\T)}+\left\|\int_0^t \mathrm{e}^{i(t-s) \partial_x^2} J^{-\epsilon} F(s) d s\right\|_{L_{t, x}^6([0,\sigma]\times\T)} \leq C\|F\|_{L_{t, x}^{\frac{4}{3}}([0,\sigma]\times\T)}.
$$
\end{itemize}
\end{lemma}
We refer to \cite[Propositions 2.1 and 2.36]{Bourgain1993GFA} and \cite[(2.5)--(2.7)]{Bourgain1994CMP} for the proofs of these results. 
%Later, we will use the abbreviation $J^{-}$ for $J^{-\epsilon}$ in above. 
%Moreover, for $A\in \R$, we introduce $A\pm$ to express $A\pm \epsilon$ for an arbitrarily small $ \epsilon>0$.

\begin{lemma}\label{soluest}
Let $u$ be the solution of \eqref{model} with initial data $u_0\in  H^\gamma$ for some $\gamma>0$.
Then there exists a constant $C$ such that
\begin{align*}
    \|J^\gamma u\|_{L_t^\infty L^2_x([0,T]\times \T)} +  \|J^\gamma u\|_{ L^4_{t,x}([0,T]\times \T)}
  +    \|J^{\gamma-} u\|_{L^6_{t,x}([0,T]\times \T)}
    \le C,
\end{align*}
where the constant $C$ only depends on $\|u_0\|_{H^\gamma}$ and $T$.
\end{lemma}
The proof of Lemma \ref{soluest} can be found in \cite[Theorem 4.45 and Proposition 5.73]{Bourgain1993GFA}, \cite[Theorem 1]{Bourgain1994CMP} and the references therein. 
%The boundedness of $\|J^\gamma u\|_{L^\infty_t L^2_x([0,T]\times \T)}$ in Lemma \ref{soluest} is proved in \cite[Theorem 1]{Bourgain1994CMP}. The boundedness of $J^\gamma u$ in $L^4_{t,x}([0,T]\times \T)$ and the boundedness of $J^{\gamma-} u$ in $L^6_{t,x}([0,T]\times \T)$ can be obtained in the same way. 

\begin{lemma}\label{T1}
    Let the operator $T$ be defined by
    \begin{align}\label{mu1d}
        \widehat{(Tf)}_k= m(k) \hat f_{k} ,
    \end{align}
    where $m:\Z\rightarrow\C$ is a Fourier multiplier. 
If $m$ satisfies
    \begin{align*}
        \sum_{k\in\Z} |m(k+1)-m(k)|\le A,
\qquad
        \lim_{k\rightarrow -\infty} m(k)=0,
    \end{align*}
then for any $f\in L^p(\T)$ with $1<p<\infty${\rm:}, the following estimate holds:
\begin{align*}
\|Tf\|_{L^p}\lesssim A \|f\|_{L^p}.
\end{align*}
\end{lemma}
This lemma can be found in \cite[P. 71]{MS2013} and \cite{Pureorapplied2021M}.
Inspired by the idea of its proof, we obtain the following estimate, which is crucial for the analysis of low-frequency errors.
\begin{lemma}\label{T}
    Let the operator $T$ be defined by
    \begin{align}\label{def:T}
        \widehat{T(f,g)}_k=\sum_{k=k_1+k_2} m(k_1,k_2) \hat f_{k_1} \hat g_{k_2} , 
    \end{align}
    where $m:\Z\times \Z\rightarrow\C$ satisfies:  
    \begin{align}\label{defA}
        &\sum_{k_1,k_2\in\Z} |m(k_1,k_2)-m(k_1,k_2-1)-m(k_1-1,k_2)+m(k_1-1,k_2-1)|\le A,\\
        &\lim_{k_1\rightarrow -\infty} m(k_1,k_2)=0\,\,\,\mbox{for every}\,\,\,k_2\in\Z
        \quad\mbox{and}\quad  \lim_{k_2\rightarrow -\infty} m(k_1,k_2)=0 \,\,\,\mbox{for every}\,\,\, k_1\in\Z . \notag
    \end{align}
Then for any $f\in L^{p_1}$, $g\in L^{p_2}$, with $1<p,\ p_1,\ p_2<\infty$ and $\frac{1}{p_1}+ \frac{1}{p_2} = \frac{1}{p}$, 
it holds that
    \begin{align*}
        \|T(f,g)\|_{L^p}\lesssim A \|f\|_{L^{p_1}} \|g\|_{L^{p_2}}.
    \end{align*}
\end{lemma}

\begin{proof}
We assume that $f$ and $g$ are trigonometric polynomials so that $\hat f (k)$ and $\hat g(k)$ have compact supports.
The behavior of $m(k_1,k_2)$ as $k_1\rightarrow-\infty$ and $k_2\rightarrow-\infty$ implies that we can write
    \begin{align*}
m(k_1,k_2)&=\sum_{j_2\le k_2} 
      \Big[\sum_{j_1\le k_1} \big(m(j_1,j_2)-m(j_1-1,j_2)\big)-
       \sum_{j_1\le k_1} \big(m(j_1,j_2-1)-m(j_1-1,j_2-1)\big)\Big]\\
    &=\sum_{j_2\le k_2} \sum_{j_1\le k_1} \mu(j_1,j_2),
 \end{align*}
 where $\mu(j_1,j_2)= \big[m(j_1,j_2)-m(j_1-1,j_2)
      -m(j_1,j_2-1)+m(j_1-1,j_2-1)\big]$.
This shows that 
\begin{align*}
    T(f,g)
    &=\sum_{k\in\Z} \sum_{k=k_1+k_2} \sum_{j_2\le k_2} \sum_{j_1\le k_1} \mu(j_1,j_2) \hat f_{k_1} \hat g_{k_2} \fe^{i kx}.
\end{align*} 
Changing the order of summation yields
\begin{align*}
     T(f,g) &=\sum_{j_1\in\Z} \sum_{j_2\in\Z}   
     \sum_{\substack{k=k_1+k_2\\k_1 \ge j_1, k_2 \ge j_2}}
     \mu(j_1,j_2) \hat f_{k_1} \hat g_{k_2} \fe^{ i kx} 
     \le \sum_{j_1,j_2} |\mu(j_1,j_2)| 
   \cdot | T_{j_1}f \cdot T_{j_2}g|,
\end{align*}
where $T_{j_1}f$ and $T_{j_2}g$ are defined as follows: 
%where for $j=1, 2$,
\begin{align*}
\widehat {( T_{j_i} f)}_k=m_{j_i}(k)\hat f_k,\qquad
m_{j_i}(k)
= \left\{\begin{aligned}
& 1
 &\quad \mbox{if  }  k\geq j_i,\\
 &0 &\quad \mbox{if  }  k< j_i.
 \end{aligned}\right.
\end{align*}
Taking the $L^p$ norm and applying H\"older's inequality with $1/p=1/p_1+1/p_2$ gives: 
\begin{align*}
        \|T(f,g)\|_{L^p}\lesssim A \sup_{j_1,j_2} \Big\|  T_{j_1}f \cdot T_{j_2}g\Big\|_{L^p}
    \lesssim A \sup_{j_1} \|T_{j_1} f\|_{L^{p_1}}
  \cdot  \sup_{j_2} \|T_{j_2} g\|_{L^{p_2}}.
    \end{align*}
The boundedness of the last term is guaranteed by Lemma \ref{T1}. 
A standard density argument then extends the result to all $f\in L^{p_1}$ and $g\in L^{p_2}$.
This completes the proof of Lemma \ref{T}. 
%Therefore, we obtain the following result for $p\in (1,\infty)$:
% \begin{align*}
%        \|T(f,g)\|_{L^p}\lesssim A\|f\|_{L^{p_1}} \|g\|_{L^{p_2}},
%        \quad 1/p=1/p_1+1/p_2.
%    \end{align*}
\end{proof}

\begin{cor}\label{corrolary:mk1k2}
Let the operator $T$ be defined as in \eqref{def:T}, with 
\begin{equation*}
    m(k_1,k_2) =
    \left\{
    \begin{aligned}
        & \frac{e^{2isk_1k_2} -1}{k_1k_2} &&\mbox{for}\,\,\, k_1k_2 \not= 0,\\
        & 0 && \text{otherwise}.
    \end{aligned}
    \right.
\end{equation*}
Then, for $1<p,\ p_1,\ p_2<\infty$ and $f\in L^{p_1}$, $g\in L^{p_2}$, we have
\begin{align}\label{est:T1}
\|T(P_{\le N}f, P_{\le N}g)\|_{L^p}\lesssim (\tau + \tau^2 N^2 + \tau^3 N^4) \|f\|_{L^{p_1}} \|g\|_{L^{p_2}}
\quad \mbox{when}\,\,\, \frac{1}{p_1}+\frac{1}{p_2} = \frac{1}{p} .
\end{align}
\end{cor}

\begin{proof}
The proof follows directly from Lemma~\ref{T} once we establish an estimate for $A$ in \eqref{defA}.
We begin by decomposing $A = A_1+A_2+A_3$ 
corresponding to the following partition of $\mathbb{Z}^2$. 
Let  
\begin{align*}
&\Sigma_1 = \{(0,0),(1,0),(0,1),(1,1)\},\\
&\Sigma_2 = \{(k_1,k_2): k_1\in \{0,1\} \text{ or } k_2\in \{0,1\}\}\backslash \Sigma_1,
\end{align*}
and define $\Sigma_3 = \Z^2\backslash(\Sigma_1\cup \Sigma_2)$.
Set
\begin{align*}
    &A_i = \sum_{(k_1,k_2)\in \Sigma_i} |m(k_1,k_2)-m(k_1,k_2-1)-m(k_1-1,k_2)+m(k_1-1,k_2-1)|.
\end{align*}
By applying a Taylor expansion at the point $(k_1,k_2)$ and expressing the remainder in Lagrange form, 
we find that for some $ \theta_1,\theta_2,\theta_3\in (0,1)$, 
\begin{align}\label{ComputA3}
A_3 &= \sum_{(k_1,k_2)\in\Sigma_3} |m(k_1,k_2)-m(k_1,k_2-1)-m(k_1-1,k_2)+m(k_1-1,k_2-1)|\\
\notag
&= 
\sum_{(k_1,k_2)\in\Sigma_3} \Big| \partial_1\partial_2 m(k_1,k_2) + 
\frac16 \Big(\partial_1^3 m(k_1-\theta_1,k_2) + 
\partial_2^3 m(k_1,k_2-\theta_2) - 
(\partial_1+\partial_2)^3 m(k_1-\theta_3,k_2-\theta_3)\Big)\Big|.
\end{align}
In general, the parameters $\theta_i$ in $A_3$ may depend on $(k_1,k_2)$.
For the derivatives of $m$, we have
\begin{align}\label{d1m}
    &\partial_1 m(k_1,k_2) = e^{2isk_1k_2}\frac{e^{-2isk_1k_2} - 1 +2isk_1k_2}{k_1^2k_2},\\
    &\partial_1\partial_2 m(k_1,k_2) = -e^{2isk_1k_2}\frac{e^{-2isk_1k_2} - 1 +2isk_1k_2-(2isk_1k_2)^2}{k_1^2k_2^2},\notag\\
    &\partial_1^2 m(k_1,k_2) = -2e^{2isk_1k_2}\frac{e^{-2isk_1k_2} - 1 +2isk_1k_2 - \frac12 (2isk_1k_2)^2}{k_1^3k_2},\notag\\
    &\partial_1^3 m(k_1,k_2) = 6e^{2isk_1k_2}\frac{e^{-2isk_1k_2} - 1 +2isk_1k_2 - \frac12 (2isk_1k_2)^2+\frac16(2isk_1k_2)^3}{k_1^4k_2}\notag.
\end{align}
By a direct calculation, it is easy to show that for any $x\in \mathbb{R}$, $|e^{ix}-1|\le |x|$ and $|e^{ix}-1+ix|\le c|x|^2$ 
for some constant $c>0$. 
Since $\theta_1\in(0,1)$, it follows that 
\begin{align*}
\sum_{(k_1,k_2)\in\Sigma_3} |\partial_1^3 m(k_1-\theta_1,k_2)|
&\lesssim 
\sum_{(k_1,k_2)\in\Sigma_3}
\frac{s^2|k_2|^2}{|k_1- \theta_1|^2|k_2|}
+\frac{s^3|k_2|^3}{|k_1- \theta_1||k_2|}\\
&\hspace{-2cm}\lesssim  
\sum_{k_2=1}^{N}
\Big[
\sum_{k_1=2}^N \frac{s^2|k_2|^2}{|k_1-1|^2|k_2|}
+\frac{s^3|k_2|^3}{|k_1-1||k_2|}
+\sum_{k_1=-N}^{-1} \frac{s^2|k_2|^2}{|k_1|^2|k_2|}
+\frac{s^3|k_2|^3}{|k_1||k_2|}
\Big]\\
&\hspace{-2cm}\lesssim s^2 N^2 + s^3N^4,
\end{align*}
where the last inequality uses the convergence of the partial sum of $1/k_1^2$.
Other terms in \eqref{ComputA3} involving third-order derivatives can be estimated in a similar way. This yields 
\begin{align*}
A_3 \lesssim \tau^2 N^2 + \tau^3 N^4.
\end{align*}
By symmetry of $k_1$ and $k_2$, $A_2$ can be written as 
\begin{align*}
A_2 =&\, 2\sum_{k_1=2}^N |m(k_1,1)-m(k_1-1,1)|+|m(k_1,-1)-m(k_1-1,-1)|\\
&+2\sum_{k_1=-N}^{-1} |m(k_1,1)-m(k_1-1,1)|+|m(k_1,-1)-m(k_1-1,-1)|\\
\lesssim&\, \tau^2N,
\end{align*}
where the last inequality uses \eqref{d1m}. Finally, we note that
\begin{align*}
    A_1 = |m(-1,-1)|+|m(-1,1)| + |m(1,-1)| + |m(1,1)| \lesssim \tau.
\end{align*}
Combining the estimates for $A_1$, $A_2$ and $A_3$ completes the proof.
\end{proof}
Using a similar argument, we also obtain the following result, which corresponds to Lemma~\ref{T1}.
\begin{cor}\label{cor:3-8}
Let $T$ be defined as in \eqref{mu1d} with $m(k) = (e^{isk^2} -1)/k^2$ for $k\ne 0$ and $m(0) = 0$. 
Then for any $f\in L^{p}(\T)$ with $p\in (1,\infty)$, the following result holds:
\begin{align}\label{est:T}
\|T(P_{\le N}f)\|_{L^p}\lesssim (\tau+\tau^2 N^2) \|f\|_{L^{p}}.
\end{align}
\end{cor}

\section{Construction of the numerical scheme and the continuation formulation}
%\section{Construction of the numerical scheme and continuation of the numerical solution}
In this section, we construct the RFS method for the cubic NLS equation by combining low- and high-frequency decomposition  with the integration-by-parts technique. 
We then define the continuation of the numerical solutions and the corresponding errors on the time interval $[0,T]$. 
For simplicity of notation, we set $\lambda=1$ in \eqref{model};
the case $\lambda=-1$ can be treated analogously. 

\subsection{Construction of the numerical scheme}\label{sec:4-1}
By Duhamel's formula, we write the solution of the NLS equation \eqref{model}
as
\begin{align*}
u(t_n+\sigma) &=\tst{i\sigma} u(t_n) 
        - i \int_{t_n}^{t_n+\sigma} \tst{i(t_n+\sigma-s)}
	\left[ |u(s) |^2 u(s)\right] ds.
\end{align*}
Then, by introducing the twisted variable
$v(t)=\fe^{-it\partial_x^2}u(t)$, we obtain
\begin{align}\label{eq:vs}
v(t_{n}+\sigma) &=v(t_n) 
        - i \int_{t_n}^{t_{n}+\sigma} \tst{-is}
	\left[ \overline{\tst{is}v(s)} \cdot \tst{is}v(s)\cdot \tst{is}v(s)\right] ds.
\end{align}
Substituting $\sigma=\tau$ and the decomposition $v = P_{\le N} v+ P_{>N}v$ into  \eqref{eq:vs}, we can split $v(t_{n+1})$ into the following parts: 
\begin{subequations}\label{subs1}
\begin{align}
    v(t_{n+1}) &=v(t_n) 
    - i \int_{t_n}^{t_{n+1}} \tst{-is}
	\left[ |\tst{is}P_{\le N} v(s) |^2 
 \cdot \tst{is}P_{\le N} v(s)\right] ds\\
 \label{eq14}
 &\quad- i \int_{t_n}^{t_{n+1}}  \tst{-is}
	\left[ |\tst{is}P_{>N}v(s) |^2
       \cdot \tst{is}P_{>N}v(s) \right] ds\\
       \label{0-1}
&\quad - 2i \int_{t_n}^{t_{n+1}}  \tst{-is}
	\left[ |\tst{is}P_{\le N}v(s) |^2
       \cdot \tst{is}P_{>N}v(s) \right] ds\\
&\quad -i\int_{t_n}^{t_{n+1}}  \tst{-is}
	\left[ \tst{-is}P_{> N}\bar v(s)
       \cdot \big(\tst{is}P_{\le N}v(s) \big)^2\right] ds\\
       \label{0-2}
&\quad - 2i \int_{t_n}^{t_{n+1}}  \tst{-is}
	\left[ |\tst{is}P_{>N}v(s) |^2
       \cdot \tst{is}P_{\le N}v(s) \right] ds\\
\label{eq18}
&\quad -i \int_{t_n}^{t_{n+1}}  \tst{-is}
	\left[ \tst{-is}P_{\le N}\bar v(s) 
       \cdot \big(\tst{is}P_{> N}v(s)\big)^2 \right] ds,
\end{align}
\end{subequations}
%where the factor $2$ in \eqref{0-1} and \eqref{0-2} collects the repeated cross terms arising from the quadrature term of $\tst{is}v(s)$ in \eqref{eq:vs}.
By using the Fourier transform and its inverse, we get
\begin{align}\label{19c}
   \eqref{0-1}
    =-2i{\mathcal{F}}^{-1}  \sum_{k=k_1+k_2+k_3}
\int_{t_n}^{t_{n+1}} e^{is \phi}
    \widehat {P_{\le N} \bar v}(k_1,s)
    \widehat {P_{\le N} v}(k_2,s)
    \widehat {P_{>N} v}(k_3,s)\,ds,
\end{align}
where the phase function $\phi$ is given by 
\begin{align}
    \label{phi}
    \phi=k^2+k_1^2-k_2^2-k_3^2 = 2(k_1+k_2)(k_1+k_3).
\end{align}
As we shall prove later, the leading term of \eqref{0-1}  corresponds to $\phi = 0$.
According to the frequency decomposition in \eqref{0-1}, $\phi=0$ implies $k_1+k_2=0$.
This leading term can thus be written explicitly as  
\begin{align*}
   &  \quad -2i {\mathcal{F}}^{-1}  \sum_{0=k_1+k_2}
\int_{t_n}^{t_{n+1}} 
    \widehat {P_{\le N} \bar v}(k_1,s)
    \widehat {P_{\le N} v}(k_2,s)
    \widehat {P_{>N} v}(k,s)\,ds\\
&=-2i\int_{t_n}^{t_{n+1}}  \Pi_0(|P_{\le N} v(s)|^2) \cdot 
       P_{> N}v(s)\,ds.
\end{align*}
Besides the analogous term from \eqref{0-2},
all other contributions from \eqref{eq14}--\eqref{eq18} are higher-order approximations.
We denote the sum of these leading terms by
\begin{align}\label{def:L}
\mathcal{L}( v(s)) = 
-2i \left(
 \Pi_0(|P_{> N} v(s)|^2) \cdot P_{\le N}v(s) 
    + \Pi_0(|P_{\le N} v(s)|^2) \cdot P_{> N}v(s)
\right).
\end{align}
They will be retained in the numerical scheme.
Accordingly, \eqref{subs1} becomes 
\begin{align}\label{eq1}
v(t_{n+1}) &=v(t_n) + \mathcal{K} + \int_{t_n}^{t_{n+1}} \mathcal{L}(v(s))\,ds +R_1(t_n,t_{n+1})
+R_2(t_n,t_{n+1}),
\end{align}
where the low-frequency term is
\begin{align*}
    \mathcal{K}&=  - i \int_{t_n}^{t_{n+1}} \tst{-is}
	\left[ |\tst{is}P_{\le N} v(s) |^2 
 \cdot \tst{is}P_{\le N} v(s)\right] ds,
\end{align*}
and $R_1+R_2$ accounts for the error caused by the high-frequency truncation. Let us denote 
\begin{align}  \label{def-A}
 \mathcal{A}=\Big\{(T_1,T_2,T_3) : \
 &   T_i\in \{P_{\le N}, P_{>N}\}, \ i=1,2,3, \
    (T_1,T_2,T_3)\not=( P_{\le N},P_{\le N},P_{\le N}), \notag\\
 &   (T_1,T_2,T_3)\not=( P_{> N},P_{> N},P_{> N})\Big\},
\end{align} 
and 
\begin{align}
\label{R1*}
R_{1}(t_n,t_{n+1})&=
- i \int_{t_n}^{t_{n+1}}  \tst{-is}
	\left[ |\tst{is}P_{>N}v(s) |^2
       \cdot \tst{is}P_{>N}v(s) \right] ds,\\
\label{R2*}
R_{2}(t_n,t_{n+1})&=-i {\mathcal{F}}^{-1} 
\sum_\mathcal{A}
\sum_{\substack{k=k_1+k_2+k_3\\\phi\not=0}}
\int_{t_n}^{t_{n+1}} e^{is \phi}
    \widehat {T_1 \bar v}(k_1,s)
    \widehat {T_2 v}(k_2,s)
    \widehat {T_3 v}(k_3,s)\,ds.
\end{align}
Note that $R_i(0,t)$, $i=1,2$ can be defined analogously by replacing the integration interval with $(0,t)$. 
Rewriting the low-frequency term $\mathcal{K}$, we have
\begin{align*}
  - i \int_{0}^{\tau} \tst{-i(t_n+s)}
	\left[ |\tst{i(t_n+s)}P_{\le N} v(t_n+s) |^2 
 \cdot \tst{i(t_n+s)}P_{\le N} v(t_n+s)\right] ds.
\end{align*}
We approximate this term by freezing the phase and approximate the nonlinearity by $v(t_n+s)\approx v(t_n)$. 
This yields
\begin{align}\label{eq2}
\mathcal{K}= J +\tilde R_1,
\end{align}
where
\begin{align*}
   J&=  - i \int_{0}^{\tau} \tst{-i(t_n+s)}
	\left[ |\tst{i(t_n+s)}P_{\le N} v(t_n) |^2 
 \cdot \tst{i(t_n+s)}P_{\le N} v(t_n)\right] ds,\\
\tilde R_1& = -i\int_{0}^{ \tau}
	\tst{-i(t_n+s)} \left[ |\tst{i(t_n+s)} P_{\le N}v(t_n+s)|^2 \cdot 
				\tst{i(t_n+s)} P_{\le N}v(t_n+s) \right.\\
   &\hspace{3cm}\left. - |\tst{i(t_n+s)} P_{\le N}v(t_n)|^2 \cdot 
				\tst{i(t_n+s)} P_{\le N}v(t_n) \right] ds.
\end{align*}
By Fourier transform, the $k$-th Fourier coefficient of $J$ is given by
\begin{align*}
   \widehat J_k=-i\int_0^ \tau 
		\sum_{\substack{k = k_1+k_2+k_3\\|k_i|\le N,i=1,2,3}}  e^{i(t_n+s)\phi}
		\hat  {\bar v}_{k_1}(t_n) 
                  \hat  { v}_{k_2}(t_n) 
			 \hat  { v}_{k_3}(t_n)  ds,
\end{align*}
where $\phi$ is defined in \eqref{phi}.
Further, we use the following formula to approximate the phase function,
\begin{align*}
    e^{is\phi}= e^{2is(kk_1+k_2k_3)}
      = e^{2iskk_1}+e^{2isk_2k_3}-1
        +(e^{2iskk_1}-1)(e^{2isk_2k_3}-1).
\end{align*}
Therefore, we obtain
\begin{align}\label{eq3}
&J= -i {\mathcal{F}}^{-1}  \int_0^ \tau 
		\sum_{\substack{k = k_1+k_2+k_3\\|k_i|\le N,i=1,2,3}}  
       \left( e^{2iskk_1} + e^{2isk_2k_3} -1\right)
       \fe^{it_n\phi}
		\hat  {\bar v}_{k_1}(t_n) 
                  \hat  { v}_{k_2}(t_n) 
			 \hat  { v}_{k_3}(t_n) ds 
   +  R_3(v(t_n)),
\end{align}
where $R_3(v(t_n))$ is the error arising from approximating the low-frequency term, and
\begin{equation}\label{RR}
{R}_3(v(t_n))  = -i {\mathcal{F}} ^{-1}\int_0^\tau 
	\sum_{\substack{k = k_1+k_2+k_3\\|k_i|\le N,i=1,2,3}}  
		\left( e^{2iskk_1} -1\right) \left( e^{2isk_2k_3} -1\right)  \fe^{it_n\phi}
		\hat  {\bar v}_{k_1}(t_n) 
                  \hat  { v}_{k_2}(t_n) 
			 \hat  { v}_{k_3}(t_n) ds.
\end{equation}
Further, we approximate
\begin{align}\label{eq4}
\int_{t_n}^{t_{n+1}} \mathcal{L}(v(s))\,ds = \tau \mathcal{L}(v(t_n)) + \tilde{R}_2.
\end{align}
Combining
\eqref{eq1}, \eqref{eq2}, \eqref{eq3} and
\eqref{eq4} with the definition of $ \mathcal{L}$ in \eqref{def:L}, we arrive at
\begin{align*}
    v(t_{n+1})=\Phi(v(t_n))+R_1(t_n,t_{n+1})
    +R_2(t_n,t_{n+1})+R_3(v(t_n))+\tilde R_1 +\tilde{R}_2,
\end{align*}
where $\Phi$ is defined by
\begin{align*}
    \Phi(v)&=v-i{\mathcal{F}}^{-1}
	\int_0^ \tau 
		\sum_{\substack{k = k_1+k_2+k_3\\|k_i|\le N,i=1,2,3}}  
       \left( e^{2iskk_1} + e^{2isk_2k_3} -1\right)\fe^{it_n\phi}
		\hat  {\bar v}_{k_1} 
                  \hat  { v}_{k_2} 
			 \hat  { v}_{k_3} ds + \tau \mathcal{L}(v).
\end{align*}
For $\Phi$ given above, we define the numerical integrator  as
\begin{align}\label{scheme3-1}
    v^{n+1}=\Phi(v^n), \quad v^0=u_0.
\end{align}
Substituting $v^n=\fe^{-it_n\partial_x^2}u^n$ into \eqref{scheme3-1}, we obtain the semidiscrete RFS method in \eqref{def:LRI-1ord}. 

\subsection{Continuation of the numerical solution}
In order to analyze the error of the numerical solution given by the semidiscrete RFS method, we rewrite \eqref{scheme3-1} into the following form in terms of \eqref{eq3}: 
\begin{align*}
    v^{n+1}&= v^n-i\int_{t_n}^{t_{n+1}}
    \tst{-is}\Big[ | \tst{is} P_{\le N} { v^n}|^2 
    \cdot \tst{is} P_{\le N} { v^n}\Big]\,ds + \tau \mathcal{L}(v^n) - R_3(v^n).
\end{align*}
We denote $I_n=[t_n, t_{n+1}]$ and introduce a function $\mathcal{V}_n(t)=\mathcal{V}_n(t,\cdot)$ defined on $I_n\times \T$, i.e., 
\begin{align}\label{nv} 
\mathcal{V}_n(t)
=&\ v^n -i\int_{t_n}^t
    \tst{-is}\Big[ | \tst{is} P_{\le N} { v^n}|^2 
    \cdot \tst{is} P_{\le N} { v^n}\Big]\,ds
    +\frac{t-t_n}{\tau} \left[ \tau \mathcal{L}(v^n) - R_3(v^n)\right].
\end{align}
The definition of $\mathcal{V}_n(t)$ ensures that $\mathcal{V}_n(t_n) = v^{n}$, $\mathcal{V}_n(t_{n+1}) = v^{n+1}$ and   $\mathcal{V}_n(t,x)$ can be reformulated into the following form
\begin{align}\label{nv2}
\mathcal{V}_n(t)=&\ v^n-i\int_{t_n}^t
    \tst{-is}\Big[ | \tst{is} P_{\le N} {  \mathcal{V}_n(s)}|^2 
    \cdot \tst{is} P_{\le N} {  \mathcal{V}_n(s)}\Big]\,ds\notag\\
&+  \int_{t_n}^t \mathcal{L}( \mathcal{V}_n(s)) ds
 - \sum_{i=3}^5 R_i(t_n,t;v^n),
\end{align}
where 
\begin{align}\label{def:IntRi}
R_i(t_n,t;v^n) &= \int_{t_n}^t R_{i,n}^*(s) ds \quad\mbox{for}\,\,\, i = 3,4,5, 
\end{align}
with 
\begin{align}
\label{def:R_3}
R_{3,n}^*(s)&= \tau^{-1} R_3(v^n),\\
\label{def:R_4}
R_{4,n}^*(s)&= \mathcal{L}( \mathcal{V}_n(s)) - \mathcal{L}(v^n),\\
\label{def:R_5}
R_{5,n}^*(s)&= i\tst{-is} \left[
    | \tst{is} P_{\le N} { v^n}|^2 
    \cdot \tst{is} P_{\le N} { v^n}
    - | \tst{is} P_{\le N} {  \mathcal{V}_n(s)}|^2 
    \cdot \tst{is} P_{\le N} {  \mathcal{V}_n(s)}
\right].
\end{align} 
Let the characteristic function of $I_n$ be denoted as $ \chi_n(t)$. 
We introduce the continuation of the numerical approximations $u^n = \tst{it_n} v^n$ in $[0,T]$ by 
$$
\mathcal{U}(t,x) = \sum_{n=0}^{L_0-1} \chi_n(t) \mathcal{U}_n(t,x),
$$
where $\mathcal{U}_n(t,x)$ is defined as $\tst{it}\mathcal{V}_n(t,x)$ 
and by repeatedly applying \eqref{nv}, we obtain for $t\in I_n$, 
\begin{align*}
    \mathcal{U}_n(t,x) &= \tst{it}u^0-i\int_0^t
    \tst{i(t-s)}\Big[ | \tst{is} P_{\le N} { \mathcal{V}(s)}|^2 
    \cdot \tst{is} P_{\le N} { \mathcal{V}(s)}\Big]\,ds
    + \int_0^t \tst{it} \mathcal{L}( \mathcal{V}(s)) ds\\
    &-\tst{it} \sum_{i=3}^5\Big[
    R_i(t_n,t;v^n)+\sum_{j=0}^{n-1} R_i(t_j,t_{j+1};v^j)\Big].
\end{align*}
Comparatively, the exact solution $u$ has the following expression: 
\begin{align*}
    u(t,x)&=\tst{it}u_0-i\int_0^t
    \tst{i(t-s)}\Big[ | P_{\le N} { u(s)}|^2 
    \cdot P_{\le N} { u(s)}\Big]\,ds\\
   &\quad +\tst{it}\Big[\int_0^t \mathcal{L}( v(s))ds
 +R_1(0,t)+R_2(0,t)\Big].
\end{align*} 
For later convenience, we also introduce notations for the continuation of locally defined errors, for $i=3,4,5$, 
\begin{align}\label{defRi}
R_i(0,t) &= \sum_{n=0}^{L_0-1} \chi_n(t) \Big[
	R_i(t_n,t;v^n) + \sum_{j=0}^{n-1} R_i(t_j,t_{j+1};v^j) \Big].
\end{align}
We denote by $e(t)=\mathcal{U}(t)-u(t)$ the temporally continuous error and consider the difference between the above-mentioned expressions for $\mathcal{U}(t)$ and $u(t)$. Then we obtain, for $t\in [0,T_1]$,
\begin{align}\label{errs}
e(t) &= \tst{it}e(0)-i\int_0^t  
       \tst{i(t-s)}\Big[ |  P_{\le N} { \mathcal{U}(s)}|^2 P_{\le N} { \mathcal{U}(s)} -  | P_{\le N} { u(s)}|^2  P_{\le N} { u(s)} \Big]\,ds - \tst{it}\sum_{i=1}^6 R_i (0,t),
\end{align}
where 
\begin{align}\label{def:R_6}
R_6(0,t) = \int_0^t \mathcal{L}( v(s)) - \mathcal{L}( \mathcal{V}(s)) ds.
\end{align}

\begin{rem}\label{rem-fully}\upshape 
The errors of both semi- and fully discrete schemes satisfy \eqref{errs}. The only difference in their error analysis lies in their approximations to the initial value.
\end{rem}

\section{Consistency estimates}\label{sec:errest}
To estimate $\|e(t)\|_{L_t^\infty L_x^2}$, we employ the bootstrap method within the working space $L_t^\infty L_x^2$. 
However, this approach is effective only when $\gamma>\frac18$ due to the difficulties of stability analysis at very low regularity. 
For smaller values of $\gamma$, it is necessary to establish stability estimates using a Strichartz-type norm, 
based on the estimates in Lemma \ref{stri}. 
To this end, we utilize the following $\|\cdot\|_{E}$ norm:
\begin{align*}
    \|f\|_{E(\epsilon)([0,T]\times \T)}=\|f\|_{L^\infty_t L^2_x\cap L^4_{t,x}([0,T]\times \T)}
     +\|J^{-\epsilon}f\|_{L^6_{t,x}([0,T]\times \T)},\quad \epsilon>0.
\end{align*}
For simplicity, we will write $\|\cdot\|_{E(\epsilon)}$ as $\|\cdot\|_E$.
We also introduce the following quantities for any $T_1\in(0,T]$ and $ L = \lceil \frac{T_1}{ \tau}\rceil-1$:
\begin{align}\label{defX}
&    \mathcal{X}([0,T_1])=B(\tau)^{-1} \|e(t)\|_{E([0,T_1]\times \T)},\\
\label{defY}
& \mathcal{Y}([0,T_1])=\tau^\frac16\|J^{\gamma-} P_{\le N} u^n\|_{l_n^6L^6_x}:=
\Big(\tau\sum_{n=0}^{L}\|J^{\gamma-} P_{\le N} u^n\|_{L^6}^6\Big)^{\frac16},
\end{align}
where
\begin{align*}
    B(\tau) =\left\{
\begin{aligned}
&\tau^{\frac32\gamma-}, \quad \gamma\le \frac12,\\
&\tau^{\frac{1}{2}+\frac{\gamma}{2}-},\quad \gamma> \frac12.
\end{aligned}
\right.
\end{align*}
We introduce the following notation, which will be used in the following analysis:
\begin{align}\label{defalpha}
&\alpha( \gamma) = 1 + \gamma - \frac{(1-2 \gamma)_+^2}{1+(1-2 \gamma)_+}, 
\end{align}
where $(1-2 \gamma)_+ = \max(1-2\gamma,0)$ denotes the positive part of $1-2 \gamma$. 

The estimates for the remainder terms $R_1(0,t)$ and $R_2(0,t)$ defined in \eqref{R1*}--\eqref{R2*} are presented in the following lemma.
\begin{lemma}\label{R*}
Let $\gamma\in(0,1]$ and $u_0\in H^\gamma$. 
Then for any $T_1\in (0,1]\cap (0,T]$,
there exists a constant $C>0$ depending only on 
$\|u_0\|_{H^\gamma}$ and $T$ such that the following statements hold for $N\ge 1$. 
\begin{enumerate}
\item[(1)] 
For $ \gamma\in (0,1]$, we have
\begin{equation}
\|\tst{it}R_1(0,t)\|_{E([0,T_1]\times\T)}
      \le C N^{-3 \gamma}.
\end{equation}
\item[(2)] 
For $ \gamma\in (0,1]$,
\begin{align}\label{r2inf}
\|\tst{it}R_2(0,t)\|_{L_t^\infty L_x^2([0,T_1]\times\T)}\le C (N^{-3 \gamma+} + N^{- \alpha(\gamma)+}).
\end{align}
\item[(3)]
For $ \gamma\le \frac18$,
\begin{align}
\label{r*E}
\|\tst{it}R_2(0,t)\|_{E([0,T_1]\times\T)}\le C N^{-3 \gamma+}.
\end{align}
\end{enumerate}
\end{lemma}
\begin{proof}
In view of \eqref{R1*}, we can obtain the following expression for $\tst{it}R_{1}(0,t)$: 
\begin{align*}
\tst{it}R_{1}(0,t)
=- i \int_{0}^t  \tst{i(t-s)}
	\left[ |P_{>N}u(s) |^2
       \cdot P_{>N}u(s) \right] ds.
\end{align*}
Applying Lemma \ref{stri} (ii) and Bernstein's inequality in Lemma~\ref{bound} yields: 
\begin{align*}
\big \|\tst{it}R_{1}(0,t)\big\|_{E([0,T_1]\times\T)}  & \lesssim 
\big\| \big|P_{> N}u \big|^2  
	\cdot P_{> N} u\big\|_{L^\frac43_{t,x} }
  \lesssim \big\| P_{> N}u \big\|_{L^4_{t,x}}^3
  \lesssim N^{-3\gamma}\|J^\gamma u\|_{L^4_{t,x}}^3,
\end{align*}
which proves the first part of Lemma \ref{R*}. 
The second statement can be established similarly by noting that
\begin{align*}
&\Big\|{\mathcal{F}}^{-1} 
\sum_{\substack{k=k_1+k_2+k_3\\\phi\not=0}}
\int_{0}^{t} e^{is \phi}
    \widehat {T_1 \bar v}(k_1,s)
    \widehat {T_2 v}(k_2,s)
    \widehat {T_3 v}(k_3,s)\,ds
\Big\|_{L^2_x}\\
\lesssim&\ \sum_{2^{j} \sim N} 2^{-3 \gamma j+}
\prod_{l=1}^3
 \|  P_{2^j} \tst{is} J^ {\gamma-} T_l v\|_{L^3_tL^6_x}
+\ \sum_{\substack{j_1\ge j_2\ge j_3\\2^{j_1}>N}}
2^{- \alpha(\gamma) j_1+}
\prod_{l=1}^3
 \| P_{2^{j_l}} T_l v\|_{X^ {\gamma-}},
\end{align*}
where $P_{2^j}= P_{\le 2^{j+3}}P_{\ge 2^{j-3}}$ and $\|v\|_{X^ {\gamma-}} :=\|v\|_{L^\infty_tH^{ \gamma-}_x}+ \|\partial_t v\|_{L^1_t H^ { \gamma-}_x}$.
A detailed proof of this result can be found in \cite[Lemma~2.4]{Wu2022}. 
Moreover, applying Lemma~\ref{lem:kato-Ponce} and Lemma \ref{soluest} to the expression $\partial_tv=-i e^{-it\partial_x^2}(|u|^2u)$ gives 
\begin{align}\label{bndJv} 
\big\|J^{\gamma-}\partial_t  v \big\|_{L^2_{t,x}}
=  \big\|J^{\gamma-} \tst{-it}(|u|^2u)\big\|_{L^2_{t,x}}
\lesssim \|J^{\gamma-} u\|_{L^6_{t,x}}^3\le C.
\end{align}
Since the set $ \mathcal{A}$ is finite, it follows from Lemma~\ref{bound} and the Littlewood-Paley characterization of the Sobolev norm $H^{ \gamma-}_x$ that
\begin{align*}
\|\tst{it}R_2(0,t)\|_{L_t^\infty L_x^2([0,T_1]\times\T)}
&\lesssim\ 
\sum_{2^{j} \sim N} 2^{-3 \gamma j+}
\| J^{ \gamma-} u\|_{L^6_{t,x}}^3
+\ N^{- \alpha(\gamma)+}
 \| v\|^3_{X^ {\gamma-}},\\
&\lesssim N^{-3 \gamma+} + N^{- \alpha(\gamma)+}.
\end{align*}
We emphasize that the slight loss represented by `$+ \epsilon$' in \eqref{r2inf} arises from employing the boundedness property of $\|J^{\gamma-} u\|_{L^6_{t,x}}$ in the estimates above.

For $ \gamma\le \frac18$, 
the estimate of $\|R_2(0,t)\|_{E([0,T_1]\times \T)}$ 
is obtained by adapting the above $L_t^\infty L_x^2$-norm 
bound using the technique developed in \cite[Lemma~2.4]{Wu2022}, as detailed below. 
We introduce $|k_m| = \max \{|k_1|,|k_2|,|k_3|\}\ge N $ and consider the following decomposition: 
\begin{align*}
& \Gamma_k^{ \phi\not=0}:= \{(k_1,k_2,k_3): k_1+k_2+k_3=k, k_1+k_2\not=0, k_1+k_3\not= 0\},\\
& \Gamma_k^1 := \{(k_1,k_2,k_3)\in \Gamma_k^{ \phi\not=0}: 
\frac{N}8\le |k_j|\le 8 N,\ 
\forall j \in \{1,2,3\}
\},\quad \Gamma_k^2 := \Gamma_k^{ \phi\not=0}\backslash \Gamma_k^1 . 
\end{align*}
For simplicity, we also introduce the notation:
\begin{align*}
R_{2,j}(0,t) = -i {\mathcal{F}}^{-1} 
\sum_\mathcal{A}
\sum_{ \Gamma_k^j}
\int_{0}^{t} e^{is \phi}
    \widehat {T_1 \bar v}(k_1,s)
    \widehat {T_2 v}(k_2,s)
    \widehat {T_3 v}(k_3,s)\,ds.
\end{align*}
By denoting $w = P_{\le 8N}P_{\ge\frac N 8}u$ (for brevity), we have 
\begin{align*}
\notag
\tst{it}R_{2,1}(0,t)=
-i \sum_\mathcal{A}
&\int_{0}^{t} \tst{i (t-s)} \Big[ T_1\bar w(x,s) \cdot { T_2w(x,s)} \cdot{ T_3w(x,s)}\\
\notag
&-\Pi_0 \big( T_1\bar w(x,s) \cdot T_3w(x,s)\big)  T_2w(x,s)\\
\notag
&-\Pi_0 \big( T_1\bar w(x,s) \cdot  T_2w(x,s)\big)T_3w(x,s)\\
&+ T_1\bar w (-x,s)
    * ({ T_2w}(x,s)*
      T_3w(x,s))
     \Big]\,ds .
\end{align*}
The last line arises from duplicated terms corresponding to the cases $k_1+k_2=0$ and $k_1+k_3=0$, i.e., 
\begin{align*}
{\mathcal{F}}^{-1} (\widehat { T_1\bar w}(-k,s) \widehat { T_2w}(k,s) \widehat {  T_3w}(k,s)) 
= T_1\bar w (-x,s) * (  T_2w(x,s) *  T_3w(x,s)).
\end{align*}
By applying Lemma~\ref{stri} (ii), we derive 
\begin{align}\label{est:R21}
\notag
\| \tst{it}R_{2,1}(0,t)\|_{E([0,T_1]\times\T)}
&\lesssim 
\|T_1\bar w \cdot { T_2w} \cdot{T_3w} \|_{L^{\frac43}_{t,x}}
+ \| T_1\bar w (-x,s) * ( T_2w(x,s) * T_3w(x,s))\|_{L^{\frac43}_{t,x}}\\
&\quad\notag+\|\Pi_0 \big(T_1\bar w \cdot T_3w\big)  T_2w\|_{L^{\frac43}_{t,x}}
+\|\Pi_0 \big( T_1\bar w \cdot T_2w\big)  T_3w\|_{L^{\frac43}_{t,x}}\\
&\lesssim N^{-3 \gamma} \big( \| J^ \gamma u\|_{L^4_{t,x}}^3 + \| u\|_{L^\infty_t H^\gamma_x}^3\big),
\end{align}
where the first line is estimated using H\"older's inequality, Lemma~\ref{bound}
and Young's convolution inequality, and the second line is estimated by using
\begin{align*}
&\| \Pi_0 (T_1\bar w \cdot  T_3w) T_2u\|_{L^{\frac43}_{t,x}}
\lesssim \|\Pi_0 ( T_1\bar w \cdot  T_3w)\|_{L^\infty_t}
 \|T_2w\|_{L^{\frac43}_{t,x}}
\lesssim \| w\|_{L_t^\infty L_x^2}^3
\lesssim N^{-3\gamma}\| u\|_{L_t^\infty H^{\gamma}_x}^3.
\end{align*}

Our estimation of $R_{2,2}(0,t)$ relies on integration by parts, which leads to the following expression: 
\begin{align}
\label{sum1}
R_{2,2}(0,t) &= -  \mathcal{F}^{-1} \sum_\mathcal{A}
\sum_{ \Gamma_k^2}
\frac{1}{\phi} e^{is \phi}
    \widehat {T_1 \bar v}(k_1,s)
    \widehat {T_2 v}(k_2,s)
    \widehat {T_3 v}( k_3,s) \Big|_0^{t}\\
    \label{sum2}
&\qquad +\mathcal{F}^{-1}\sum_\mathcal{A}
\sum_{ \Gamma_k^2} \int_0^{t}
\frac{1}{\phi} e^{is \phi}
 \partial_s\big[   \widehat {T_1 \bar v}(k_1,s)
    \widehat {T_2 v}(k_2,s)
    \widehat {T_3 v}( k_3,s) \big]\,ds\\
&= S_B + S_I,
\notag
\end{align}
where $S_B$ and $S_I$ denote the boundary and integral terms, respectively. 
By a straightforward, but length and careful case-by-case analysis, one can show that any triple $(k_1,k_2,k_3)$ satisfying
\begin{align*}
 \max\{|k_1+k_2|,|k_1+k_3|\}\le |k_m|/8, 
% \textrm{ and }
%    \min_{i=1,2,3}\{|k_i|\}\le N< |k_m|
\end{align*}
must belong to the set $ \Gamma_k^1$. 
Consequently, for every triple in the complementary set $\Gamma_k^2$, 
it follows that either $ |k_1+k_2|\gtrsim |k_m|$ or $|k_1+k_3|\gtrsim |k_m|$. 
Without loss of generality we can assume that $ |k_1+k_2|\gtrsim |k_m|$.
We further decompose $ \Gamma_k^2$ into 
\begin{align*}
\Gamma_k^{2,1} &:= \{(k_1,k_2,k_3)\in \Gamma_k^{ \phi\not=0}: |k_1+k_2|\gtrsim |k_m|, |k_1+k_3|\gtrsim |k_m|^\frac13\},\\
\Gamma_k^{2,2} &:= \{(k_1,k_2,k_3)\in \Gamma_k^{ \phi\not=0}: |k_1+k_2|\gtrsim |k_m|, |k_1+k_3|\ll |k_m|^\frac13\} .
\end{align*}
We then decompose 
$S_B = S_{B,1} + S_{B,2}$ 
and $S_I = S_{I,1} + S_{I,2}$, 
where $S_{B,j}$ and $S_{I,j}$ denote the expressions in \eqref{sum1} and \eqref{sum2}, respectively, 
with the set $ \Gamma_k^2$ replaced by $ \Gamma_k^{2,j}$. 

For $\Gamma_k^{2,1}$, the phase satisfies $|\phi|\gtrsim |k_m|^{\frac43}$.
Then, by the  embeddings $H^{\frac14}\hookrightarrow L^4$, $H^{\frac13}\hookrightarrow L^6$, 
we have for $(T_1,T_2,T_3)\in \mathcal{A}$, 
\begin{align}\label{S121}
\notag
\|\tst{it} S_{B,1}\|_{E([0,T_1]\times\T)}
&\lesssim \| \tst{it} J^{\frac13}S_{B,1} \|_{L_t^\infty L_x^2}\\
&\lesssim 
\Big\|\sum_{k_1+k_2+k_3=k} |k_m|^{-1} 
|\widehat{T_1 \bar u}(k_1,s)| |\widehat{T_2 u}(k_2,s)| 
|\widehat{T_3 u}(k_3,s)| \Big\|_{L_s^\infty l^2_k}.
\end{align}
In the following, we focus on the case where $T_1=P_{>N}$, $T_2=P_{>N}$ and $T_3 = P_{\le N}$.
Other cases can be handled similarly.
In this case, we apply the inequality $ |k_m|^{-1}\le N^{-\frac12} |k_2|^{-\frac12}$.
Since $ \gamma\le \frac18$, by Plancherel identity, H\"older's inequality and Lemma \ref{bound}, we obtain
\begin{align*}
\eqref{S121}
&\lesssim 
N^{-\frac12}
\Big\|\sum_{k_1+k_2+k_3=k}
|k_2|^{-\frac12}
|\widehat{P_{> N} \bar u}(k_1,s)| |\widehat{P_{> N} u}(k_2,s)| 
|\widehat{P_{\le N} u}(k_3,s)| \Big\|_{L_s^\infty l^2_k}\\
&\lesssim
{N}^{-\frac12} \big\| {\mathcal{F}} ^{-1}|\widehat {P_{> N} \bar u}(k,s)| \big\|_{L_s^\infty L_x^{2+}}
\big\|{\mathcal{F}} ^{-1}\big[|k|^{-\frac12}|\widehat {P_{> N} u}(k,s)| 
\big]\big\|_{L_s^\infty L_x^{\infty-}}
\big\|{\mathcal{F}} ^{-1}| \widehat {P_{\le N} u}(k,s)|
\big\|_{L_s^\infty L_x^{\infty-}}\\
&\lesssim N^{-3 \gamma} \|u  \| _{L_t^\infty H_x^\gamma}^3.
\end{align*} 
For $S_{I,1}$, following the same argument in \eqref{S121}, 
we have  for $(T_1,T_2,T_3)\in \mathcal{A}$,
\begin{align*}
\notag
\|\tst{it} S_{I,1} \|_{E([0,T_1]\times\T)}
&\lesssim 
\Big\| \sum_{k_1+k_2+k_3=k}
|k_m|^{-1}
\Big| \partial_s\big[   \widehat {T_1 \bar v}(k_1,s)
    \widehat {T_2 v}(k_2,s)
    \widehat {T_3 v}( k_3,s) \big] \Big| \Big\|_{L_s^1l^2_k}\\
&\lesssim 
N^{-3\gamma+}
  \| J^{\gamma-}  \partial_t v  \| _{L^2_{t,x}} 
 \|u \| _{L_t^\infty H_x^\gamma}^2,
\end{align*}
where the boundedness of $\| J^{\gamma-}  \partial_t v  \| _{L^2_{t,x}} $ is obtained in \eqref{bndJv}.
We emphasize that the utilization of the boundedness of $\|J^{\gamma-} u\|_{L^6_{t,x}}$ 
accounts for the presence of the `$+ \epsilon$' in \eqref{r*E}.

In summary, we obtain
\begin{align}\label{S21sum}
\|\tst{it} S_{j,1} \|_{E([0,T_1]\times\T)}\lesssim N^{-3 \gamma +},\quad j \in \{B,I\}.
\end{align}
For $S_{B,2}$, we set $\tilde k_1 = k_1+k_3$.
Since at least one of $T_i$ is $P_{>N}$, we derive
\begin{align}\label{eq64}
\|\tst{it} S_{B,2} \|_{E([0,T_1]\times \T)}
&\lesssim \| \tst{it} J^{\frac13}S_{B,2} \|_{L_t^\infty L_x^2} \notag\\
&\lesssim 
\Big\|\sum_{k_3}\sum_{|\tilde k_1|\ll |k_m|^\frac13} |k_m|^{-\frac23} 
|\widehat{T_1 \bar u}(\tilde k_1-k_3,s)| |\widehat{T_2 u}(k-\tilde k_1,s)| 
|\widehat{T_3 u}(k_3,s)| \Big\|_{L_s^\infty l^2_k} \notag\\ 
&= 
\Big\|\sum_{2^j\ge N} \sum_{k_3}
\sum_{\substack{|k_m|\sim 2^j\\|\tilde k_1|\ll |k_m|^\frac13}} |k_m|^{-\frac23} 
|\widehat{T_1 \bar u}(\tilde k_1-k_3,s)| |\widehat{T_2 u}(k-\tilde k_1,s)| 
|\widehat{T_3 u}(k_3,s)| \Big\|_{L_s^\infty l^2_k} \notag\\ 
&\lesssim 
\sum_{2^j\ge N} 2^{-\frac{2j}{3}}  \Big\|\sum_{|\tilde k_1|\lesssim 2^{\frac{j}{3}}} \sum_{k_3}
|\widehat{T_1 \bar u}(\tilde k_1-k_3,s)| |\widehat{T_2 u}(k-\tilde k_1,s)| 
|\widehat{T_3 u}(k_3,s)| \Big\|_{L_s^\infty l^2_k} \notag\\ 
&\lesssim 
\sum_{2^j\ge N} 2^{-\frac{2j}{3}}
\big\| \widehat{T_2 u}(k,s) \big\|_{L_s^\infty l^2_k}
\Big\|  \sum_{|\tilde k_1|\lesssim 2^{\frac{j}{3}}}\sum_{k_3}
|\widehat{T_1 \bar u}(\tilde k_1-k_3,s)| 
|\widehat{T_3 u}(k_3,s)| \Big\|_{L_s^\infty} \notag\\
&\lesssim 
\sum_{2^j\ge N} 2^{-\frac{j}{3}} 
\big\| \widehat{T_2 u}(k,s) \big\|_{L_s^\infty l^2_k}
\Big\|\sum_{k_3}
|\widehat{T_1 \bar u}(\tilde k_1-k_3,s)| 
|\widehat{T_3 u}(k_3,s)| \Big\|_{L_s^\infty l^\infty_{\tilde k_1}} \notag\\
&\lesssim 
N^{-\frac13- \gamma} \| u \|_{L_t^\infty H_x^ \gamma} 
	\| u \|_{L_t^\infty L^2_x}^2 .
\end{align}
For $S_{I,2}$, applying the same argument in \eqref{eq64}, 
we have
\begin{align*}
\|\tst{it} S_{I,2} \|_{E([0,T_1]\times\T)}
&\lesssim 
\Big\|\sum_{k_3}\sum_{|\tilde k_1|\ll |k_m|^\frac13} |k_m|^{-\frac23} 
\Big| \partial_s\big[   \widehat {T_1 \bar v}(k_1,s)
    \widehat {T_2 v}(k_2,s)
    \widehat {T_3 v}( k_3,s) \big] \Big| \Big\|_{L_s^1l^2_k}\\
&\lesssim 
N^{-\frac13-\gamma+} \| J^{ \gamma-}\partial_t v  \|_{L^2_{t,x}}
\| u \|_{L_t^\infty H_x^\gamma}^2,
\end{align*}
where the boundedness of $ \| J^{ \gamma-}\partial_t v  \|_{L^2_{t,x}}$ is given in \eqref{bndJv}.
In summary, for $ \gamma\le \frac18$, we obtain
\begin{align}\label{S22sum}
\|\tst{it}S_{j,2} \|_{E([0,T_1]\times\T)}\lesssim N^{-3 \gamma+},\quad j \in \{B,I\}.
\end{align}
Combining \eqref{est:R21}, \eqref{S21sum} and \eqref{S22sum} yields \eqref{r*E}.
\end{proof}

\begin{rem}\label{rem:L8L2} \upshape 
Note that
\begin{align*}
&\alpha( \gamma) = 1 + 3\gamma - \frac{1}{2-2 \gamma} 
\ge 3 \gamma,\quad \gamma\le \frac12,\\
&\alpha( \gamma) = 1+ \gamma < 3 \gamma, \quad \gamma>\frac12,
\end{align*}
which implies that for $N = \tau^{-\frac12}$, 
\begin{align*}
\|\tst{it}R_2(0,t)\|_{L_t^\infty L^2_x([0,T_1]\times\T)}\le C B( \tau).
\end{align*}
In particular, for $ \gamma\le\frac18$ and $N = \tau^{-\frac12}$, we have
\begin{align*}
\|\tst{it}R_2(0,t)\|_{E([0,T_1]\times\T)}\le C B( \tau).
\end{align*}
\end{rem}
In the following lemma, we aim to estimate 
$\|\tst{it} R_i(0,t)\|_{E([0,T_1]\times \T)}$ for $i=3,4,5$ 
in a uniform way. 
A key observation is that these terms have the same structure, since they are piecewise-defined on each $I_n$ as
specified in the definitions of \eqref{def:R_3}--\eqref{def:R_5}. 
This allows us to decompose the global norm e.g., $\|\cdot\|_{L^4_{t,x}([0,T_1]\times\T)}$ into the $l^4_nL^4_{t,x}(I_n\times\T)$.
We can then apply the Strichartz estimate in Lemma~\ref{stri} (i). 
For $t \in (0,T_1]$ and $L = \lceil T_1/\tau\rceil -1$, the expression for $R_i(0,t)$ given by \eqref{defRi} reduces to the following unified form: 
\begin{align*}
R_i(0,t) &= \sum_{n=0}^{{L}} \chi_n(t) \Big[
	R_i(t_n,t;v^n) + \sum_{j=0}^{n-1} R_i(t_j,t_{j+1};v^j) \Big],\quad 
	i = 3,4,5.
\end{align*}
Note that $T_1$ may not be an integer multiple of $\tau$; therefore, we denote the last interval by $I_L = [L\tau, T_1]$.
\begin{lemma}\label{lem-E}
Let $i= 3,4,5$, and $T_1\in (0,1]\cap (0,T]$.
Then
\begin{align}
\label{qtE}
&\| \tst{it} R_i(0,t)\|_{E([0,T_1]\times \T)}
+ \sum_{n=0}^{L} \| R_i(t_n,t;v^n)\|_{L_t^\infty L^2_x(I_n\times\T)}
\lesssim 
\tau \sum_{n=0}^{L} \|R_{i,n}^*(s,x)\|_{L^\infty_sL^{2}_{x}(I_n\times\T)}.
\end{align}
\end{lemma}

\begin{proof}
From \eqref{def:R_3}--\eqref{def:R_5}, 
the expression \eqref{defRi} can be expressed in a uniform form, i.e., 
\begin{align*}
R_i(0,t) &= \sum_{n=0}^{L} \chi_n(t) \Big[
	\int_{t_n}^t R_{i,n}^*(s,x) ds + \sum_{j=0}^{n-1} R_i(t_j,t_{j+1};v^j) \Big]
	= R_{i,1}(0,t) + R_{i,2}(0,t).
\end{align*}
For $R_{i,1}(0,t)$, we have $\int_{t_n}^t R_{i,n}^*(s,x) ds$ for $t\in I_n$.
Then, applying Minkowski inequality, Lemma~\ref{stri} (i) and the embedding $l_n^1\hookrightarrow l_n^4$ yield
\begin{align*}
&\quad\| \tst{it} R_{i,1}(0,t) \|_{L^{4}_{t,x}([0,T_1]\times \T)}
= \Big\| \int_{t_n}^t \tst{it}  R_{i,n}^*(s,x) ds\Big\|_{l_n^4L^{4}_{t,x}(I_n\times \T)}\\\notag
&\lesssim 
\Big\| \int_{t_n}^{t_{n+1}} \|\tst{it}  R_{i,n}^*(s,x)\|_{L^{4}_{t,x}(I_n\times \T)} ds\Big\|_{l_n^4}
\lesssim \tau \Big\| \| R_{i,n}^*(s,x)\|_{L^2_x(\T)} \Big\|_{l_n^4L^\infty_s}\\
&\lesssim 
\tau \sum_{n=0}^L \|R_{i,n}^*(s,x)\|_{L^\infty_sL^{2}_{x}(I_n\times\T)}.
\end{align*}
We remark that a similar argument can be applied to 
$ \| J^-\cdot \|_{L^6_{t,x}}$ and finally we obtain
\begin{align*}
&\| \tst{it} R_{i,1}(0,t) \|_{E([0,T_1]\times \T)}\lesssim 
\tau \sum_{n=0}^{L} \|R_{i,n}^*(s,x)\|_{L^\infty_sL^{2}_{x}(I_n\times\T)}.
\end{align*}
For $R_{i,2}(0,t)$, Minkowski inequality and Lemma~\ref{stri} (i) again give the following result:
\begin{align*}
&\| \tst{it} R_{i,2}(0,t)\|_{L^4_{t,x}([0,T_1]\times \T)} 
= \Big\| \tst{it} \sum_{j=0}^{n-1} R_i(t_j,t_{j+1};v^j) \Big\|_{l^4_n L^4_{t,x}(I_n\times \T)} \\\notag
&\hspace{2cm}\le \Big\|\sum_{j=0}^{L-1} \| \tst{it} R_i(t_j,t_{j+1};v^j)\|_{L^4_{t,x}(I_n\times \T)}\Big\|_{l^4_n}
\le \sum_{j=0}^{L-1} \| \tst{it} R_i(t_j,t_{j+1};v^j)\|_{l^4_nL^4_{t,x}(I_n\times \T)}\\
&\hspace{2cm}= \sum_{j=0}^{L-1} \| \tst{it} R_i(t_j,t_{j+1};v^j) \|_{L^4_{t,x}([0,T_1]\times \T)}
\lesssim \sum_{n=0}^{L-1} \|R_i(t_n,t_{n+1};v^n)\|_{L^2(\T)}.
\end{align*}
Finally, using the integral representation of $R_i(t_n,t;v^n)$ in \eqref{def:IntRi}, we obtain
\begin{align*}
\sum_{n=0}^{L} \| R_i(t_n,t;v^n)\|_{L_t^\infty L^2_x(I_n\times\T)}\lesssim
\sum_{n=0}^{L} \int_{I_n} \|R_{i,n}^*(s,x)\|_{L^2} ds
\lesssim 
\tau \sum_{n=0}^{L} \|R_{i,n}^*(s,x)\|_{L^\infty_s L_x^2(I_n\times \T)}.
\end{align*}
That completes the proof of \eqref{qtE}.
\end{proof}

\begin{lemma}\label{lem:R3}
Let $u_0\in H^\gamma$ with $\gamma\in (0,1]$ 
and $N = \tau^{-\frac12}$. 
Then
\begin{align*}
\tau \sum_{n=0}^{L} \|R_{3,n}^*(s,x)\|_{L^\infty_sL^{2}_{x}(I_n\times\T)}
\lesssim 
\tau^{\frac32 \gamma-}
\mathcal{Y}([0,T_1])^3.
\end{align*}
\end{lemma}
\begin{proof}
From the definition of $R_{3,n}^*$ in \eqref{def:R_3}, 
we have
\begin{align*}
\tau \sum_{n=0}^{L} \|R_{3,n}^*(s,x)\|_{L^\infty_sL^{2}_{x}(I_n\times\T)}
= \sum_{n=0}^{L}\| R_3(v^n)\|_{L^2(\T)},
\end{align*}
and from \eqref{RR},
we rewrite ${R}_3(v^n)$ as
\begin{equation*}
 \hat  {R}_3(v^n)  = -i \int_0^\tau 
	\sum_{\substack{k = k_1+k_2+k_3\\|k_i|\le N,i=1,2,3}}  
		\left( e^{2iskk_1} -1\right) \left( e^{2isk_2k_3} -1\right) \fe^{it_nk^2}
		\hat  {\bar u}_{k_1}^n 
                  \hat  { u}_{k_2}^n 
			 \hat  { u}_{k_3}^n ds.
\end{equation*}
Therefore,
\begin{align*}
\|{R}_3(v^n)\|_{L^2}
\lesssim \tau  \Big\|
 \sum_{\substack{k = k_1+k_2+k_3\\|k_i|\le N,i=1,2,3}} 
		\left( e^{2iskk_1} -1\right) \left( e^{2isk_2k_3} -1\right) 
		\hat  {\bar u}_{k_1}^n
                  \hat  { u}_{k_2}^n
			 \hat  { u}_{k_3}^n\Big\|_{L^\infty_s([0,\tau]) l_k^2}.
\end{align*}
For convenience, we denote $P_{\le N} u^n$ by $\omega$ and its weak derivative by $\partial_x\omega$.
Since $|k_i|\le N$ and $|k|\le 3N$, the $L^\infty_s([0,\tau]) l_k^2$ norm is estimated by testing $\phi\in L^2$ satisfying $P_{\le 3N}\phi = \phi$:
\begin{align*}
& \Big\langle \sum_{\substack{k = k_1+k_2+k_3}}
		\left( e^{2iskk_1} -1\right) \left( e^{2isk_2k_3} -1\right) 
                \widehat  {\bar \omega}_{k_1}
                  \widehat{\omega} _{k_2}
			 \widehat  { \omega}_{k_3},
     \hat \phi_k           
     \Big\rangle_{l_k^2}\\
 =&\quad      \sum_{l\in\Z} \sum_{k_2+k_3=l} 
        m(k_2,k_3)
        \widehat {\partial_x\omega}_{k_2}	     
        \widehat {\partial_x\omega}_{k_3}\ 
 \overline{\sum_{k\in\Z} 	
    m(l-k,k)
          \widehat {\partial_x\omega}_{l-k}
           \widehat {\partial_x\phi}_k}\\
=&\ \big\langle \mathcal{F}{T\big(\partial_x\omega, \partial_x\omega\big)},  
    { \mathcal{F}{T\big(\partial_x\omega, \partial_x\phi\big)}}
  \big\rangle_{l^2}
= \frac{1}{2 \pi}\big\langle T\big(\partial_x\omega, \partial_x\omega\big) ,
    T\big(\partial_x\omega, \partial_x\phi\big)  \big\rangle_{L^2}\\
\lesssim & \  \|T\big(\partial_x\omega,\partial_x\omega\big)\|_{L^3}
      \|T\big(\partial_x\omega, \partial_x\phi\big)\|_{L^{\frac32}},
\end{align*}
where the last two lines use the Plancherel’s identity and the H\"older's inequality.
Next, we apply Lemma \ref{corrolary:mk1k2} with $p_1=p_2=6$ to handle the $L^3$ norm and with $p_1=6$, $p_2=2$ for the $L^{\frac32}$ term.
We then apply Bernstein's inequality for $\|\partial_x \phi\|_{L^2}$ to get 
\begin{align*}
\|T\big(\partial_x\omega,\partial_x\omega\big)\|_{L^3}
\|T\big(\partial_x\omega, \partial_x\phi\big)\|_{L^{\frac32}}
\lesssim (\tau^2  N^2 + \tau^3 N^4 +\tau)^2N \|\partial_x P_{\le N}u^n\|_{L^6}^3 \|\phi\|_{L^2}. 
\end{align*}
This leads to
\begin{align}\label{est:R31}
\| R_3(v^n)\|_{L^2} \lesssim  \tau(\tau^2  N^2 + \tau^3 N^4 +\tau)^2 N^{4-3\gamma+} 
 \|\partial_x^{ \gamma-} P_{\le N}u^n\|_{L^6}^3.
\end{align}
By H\"older's inequality, we have
\begin{align*}
\sum_{n=0}^{L} \|{R}_3(v^n)\|_{L^2}
    &\lesssim (\tau^2  N^2 + \tau^3 N^4 +\tau)^2 N^{4-3\gamma+} 
    \Big(\tau^\frac16 \|\partial_x^{\gamma-} 
    P_{\le N}u^n\|_{l^6_n L^6_x}\Big)^3. 
\end{align*}
Using $N= \tau^{-\frac12}$ and the definition of $ \mathcal{Y}([0,T_1])$ in \eqref{defY} leads to the proof of the lemma.
\end{proof}
\begin{rem}\upshape 
By splitting $u^n = e(t_n) + u(t_n)$, 
using the Sobolev embedding $H^{\frac13}\hookrightarrow L^6$, Lemma~\ref{bound} and Lemma~\ref{soluest}, 
we obtain a rough bound for $ \| R_3(v^n)\|_{L^2}$, $0\le n\le L$ when $N = \tau^{-\frac12}$:
\begin{align}\label{bdY}\notag
\| R_3(v^n)\|_{L^2} &\le 
\tau^{1+\frac32 \gamma-}
\left( 
\| J^{ \gamma -}P_{\le N} e(t_n))\|_{L^6} 
+ \| J^{ \gamma-} P_{\le N} u(t_n)\|_{L^6} 
\right)^3\\\notag
&\lesssim
\tau^{1+\frac32 \gamma-}( \tau^{-\frac12 - \frac32\gamma+} \| e(t)\|_{L_t^\infty L_x^2([0,T_1]\times\T)}^3 + \tau^{-\frac12} \| u\|_{L^\infty_t H_x^ \gamma}^3)\\
&\lesssim
\tau^{\frac12} \| e(t)\|_{L_t^\infty L^2_x([0,T_1]\times \T)}^3 + \tau^{\frac12+\frac32 \gamma-}.
\end{align}
\end{rem}

\begin{lemma}\label{eq45}
   Let $\gamma\in (0,1]$, $N = \tau^{-\frac12}$ and $u_0\in H^\gamma$.
Then for $t\in I_n$, $0\le n\le L$, we have the following results.
\begin{enumerate}
    \item [(i)]
    If $\gamma\in(0,\frac12]$, then
    \begin{align*}
        \| \mathcal{V}_n(t) - v^n\|_{L_t^\infty L^2_x(I_n\times \T)}
&     \lesssim
\tau^{\frac12+ \gamma-}  + \tau^{\frac12}
\big( \| e(t)\|_{L_t^\infty L_x^2(I_n\times \T)}^2+ \| e(t)\|_{L_t^\infty L_x^2(I_n\times \T)}^3\big).
    \end{align*}
\item[(ii)] If $\gamma\in(\frac12,1]$, then
\begin{align*}
    \| \mathcal{V}_n(t) - v^n\|_{L_t^\infty L_x^2(I_n\times \T)}
     \lesssim \tau  + \tau^{\frac12}
     \big( \| e(t)\|_{L_t^\infty L_x^2(I_n\times \T)}^2+ \| e(t)\|_{L_t^\infty L_x^2(I_n\times \T)}^3\big).
\end{align*}
\end{enumerate}
\end{lemma}
\begin{proof}
Note that from \eqref{nv},
\begin{align*}
    \mathcal{V}_n(t)-v^n&=-i\int_{t_n}^t
    \tst{-is}\Big[ | \tst{is} P_{\le N} { v^n}|^2 
    \cdot \tst{is} P_{\le N} { v^n}\Big]\,ds
    +\frac{t-t_n}{\tau} \left[ \tau \mathcal{L}(v^n) - R_3(v^n)\right].
\end{align*}
According to \eqref{def:L} and \eqref{bdY}, it is direct to obtain
\begin{align*}
\Big\| \frac{t-t_n}{\tau} \left[ \tau \mathcal{L}(v^n) - R_3(v^n)\right]\Big\|_{L^\infty_t L_x^2(I_n\times \T)}
&\lesssim 
\tau \| v^n\|_{L^2}^3 + \tau^{\frac12} \| e(t)\|_{L^\infty_t L_x^2(I_n\times \T)}^3 + \tau^{\frac12+\frac32 \gamma-}\\
&\lesssim 
\tau + \tau^{\frac12} \| e(t)\|_{L^\infty_t L_x^2(I_n\times \T)}^3 + \tau^{\frac12+\frac32 \gamma-}.
\end{align*}
For the remaining term, applying H\"older's inequality leads to
\begin{align}\label{est:R4V1}
\big\|| \tst{is} P_{\le N} { v^n}|^2 
    \cdot \tst{is} P_{\le N} { v^n}\big\|_{L^2} 
&\lesssim  \| \tst{is} P_{\le N} v^n\|_{L^{ \infty}}^2
\| \tst{is} P_{\le N} v^n\|_{L^{2}}.
\end{align}
In the case of $ 0<\gamma\le 1/2$, 
we use the embedding $H^{\frac12+}\hookrightarrow L^{\infty}$
together with \eqref{lem31-0}
and \eqref{lem31},
where Bernstein's inequality is applied with $q = \infty$ and $p = 2$. 
This gives
\begin{align}\label{est:R4V2}
\eqref{est:R4V1}\notag&\lesssim 
(\| \tst{is} P_{\le N} (v^n-v(t_n))\|_{L^{ \infty}}^2 + \| \tst{is} P_{\le N} v(t_n)\|_{L^{ \infty}}^2)
\|P_{\le N} v^n\|_{L^{2}}\\
&\lesssim 
(N\|e(t_n)\|^2_{L^{2}}+ N^{1-2 \gamma+} \| J^ \gamma u\|_{L_t^\infty H_x^ \gamma}^2) (\|e(t_n)\|_{L^{2}}+1).
\end{align}
Combining this with the previous estimates leads to
\begin{align}\label{est:V0}\notag
\| \mathcal{V}_n(t) - v^n\|_{L^\infty_t L_x^2(I_n\times \T)}
&\lesssim \tau^{\frac12} (\|e(t_n)\|^2_{L^{2}}+ \tau^ {\gamma-}) (\|e(t_n)\|_{L^{2}}+1) \\\notag
&\quad +\tau + \tau^{\frac12} \| e(t)\|_{L^\infty_t L_x^2(I_n\times \T)}^3 + \tau^{\frac12+\frac32 \gamma-}\\
&\lesssim \tau^{\frac12+ \gamma-} + \tau^{\frac12}( \| e(t)\|_{L^\infty_t L_x^2(I_n\times \T)}^2+ \| e(t)\|_{L^\infty_t L_x^2(I_n\times \T)}^3) .
\end{align}

For $ \gamma > \frac12$, by using \eqref{lem31} with $q = \infty$ and $p = 2$, we have
\begin{align*}
\big\|| \tst{is} P_{\le N} { v^n}|^2 
    \cdot \tst{is} P_{\le N} { v^n}\big\|_{L^2} 
&\lesssim \|  P_{\le N} v^n\|_{L^{\infty}}^2\|  P_{\le N} v^n\|_{L^{2}}\\
&\lesssim  (N\| e(t_n)\|^2_{L^2}+ \| u\|_{L^\infty_t H_x^ \gamma}^2) (\| e(t_n)\|_{L^2}+ 1).
\end{align*}
Using the same argument as in \eqref{est:V0}, we get 
\begin{align*}
\| \mathcal{V}_n(t) - v^n\|_{L^\infty_t L_x^2(I_n\times \T)} 
\lesssim\tau + \tau^{\frac12 } (\| e(t)\|_{L^\infty_t L_x^2(I_n\times \T)}^2+\| e(t)\|_{L^\infty_t L_x^2(I_n\times \T)}^3).
\end{align*}
This completes the proof of the lemma.
\end{proof}

\begin{lemma}\label{lem:R4}
Let $u_0\in H^\gamma$ with $\gamma\in (0,1]$ and let $T_1\in (0,1]\cap (0,T]$.
Then there exists a constant $C$, depending only on 
$\|u_0\|_{H^\gamma}$ and $T$, such that 
\begin{align*}
\tau \sum_{n=0}^{L} \|R_{4,n}^*(s,x)\|_{L^\infty_sL^{2}_{x}(I_n\times\T)}
\le C\big( B(\tau)
+ \| e(t)\|_{L^\infty_t L_x^2([0,T_1]\times \T)}^2
+ \| e(t)\|_{L^\infty_t L_x^2([0,T_1]\times \T)}^9\big).
\end{align*}
\end{lemma}
\begin{proof}
By definition of ${R}_{4,n}^*(s,x)$ in \eqref{def:R_4}, we derive
\begin{align*}
%\label{R4E}
\tau \sum_{n=0}^{L} \|R_{4,n}^*(s,x)\|_{L^\infty_sL^{2}_{x}(I_n\times\T)}
\lesssim 
T_1\sup_{n} \|\mathcal{L}( \mathcal{V}_n(s)) - \mathcal{L}(v^n)\|_{L^\infty_sL^{2}_{x}(I_n\times\T)}.
\end{align*}
Recalling $ \mathcal{L}$ defined in \eqref{def:L}, by inserting the intermediate terms, we can derive 
\begin{align}\label{est:L1}
\|\mathcal{L}( \mathcal{V}_n(s)) - \mathcal{L}(v^n)\|_{L_s^\infty L_x^2(I_n\times \T)}\lesssim 
\| \mathcal{V}_n(s)-v^n\|_{L_s^\infty L^2_x(I_n\times \T)}^3 
+ \| \mathcal{V}_n(s)-v^n\|_{L_s^\infty L^2_x(I_n\times \T)}+ \| e(t_n)\|_{L^2}^3.
\end{align}
Substituting the estimates in Lemma~\ref{eq45} and applying the Young's inequality lead to the desired result.
\end{proof}

\begin{lemma}\label{lem:R5}
Let $\gamma\in (0,1]$,  $T_1\in (0,1]\cap (0,T]$, $N = \tau^{-\frac12}$ and $u_0\in H^\gamma$.
Then there exists a constant $C$,
independent of $\tau$, such that 
\begin{align}\label{R5-1}
\tau \sum_{n=0}^{L} \|R_{5,n}^*(s,x)\|_{L^\infty_sL^{2}_{x}(I_n\times\T)}
&\le 
C\big( B( \tau) 
+ \| e(t)\|_{L^\infty_t L_x^2([0,T_1]\times\T)}^2 
+  \| e(t)\|_{L^\infty_t L_x^2([0,T_1]\times\T)}^9\big).
\end{align}
\end{lemma}
\begin{proof}
Recall the expression of $R_{5,n}^*$ in \eqref{def:R_5}.
By inserting intermediate terms and applying H\"older's inequality, we obtain
\begin{align*}
\|R_{5,n}^*(s,x)\|_{L^\infty_sL^{2}_{x}(I_n\times\T)}
&\lesssim 
\| P_{\le N} \tst{is} ( \mathcal{V}_n(s) - v^n)\|_{L^\infty_s L^{2}_x(I_n\times\T)}
\Big(  \| P_{\le N} \tst{is} 
	( \mathcal{V}_n(s) - v^n)\|_{L^\infty_s L_x^{\infty}(I_n\times\T)}^2\\
&\quad+ \| P_{\le N} (\tst{is}\mathcal{V}_n(s)- u(s))\|_{L^\infty_s L_x^{\infty}(I_n\times\T)}^2
+ \| P_{\le N}  u(s)\|_{L^\infty_s L_x^{\infty}(I_n\times\T)}^2
\Big).
\end{align*}
For $\gamma> \frac12$, using \eqref{lem31} with $q=\infty$, $p=2$, Lemma~\ref{eq45} (ii), Young's inequality and the boundedness of $ \| J^ \gamma u\|_{L^\infty_t L_x^2}$, we get
\begin{align*}
&\quad \|R_{5,n}^*(s,x)\|_{L^\infty_sL^{2}_{x}(I_n\times\T)}\\
&\lesssim 
\| \mathcal{V}_n(s) - v^n\|_{L_s^\infty L_x^2(I_n\times\T)} 
\left(N\| \mathcal{V}_n(s) - v^n\|_{L_s^\infty L_x^2(I_n\times\T)}^2 + N\| e(t)\|_{L^\infty_t L_x^2(I_n\times\T)}^2 + 1 \right)\\
&\lesssim \left( \tau + 
\tau^{\frac12}(\| e(t)\|_{L^\infty_t L_x^2(I_n\times\T)}^2 + \| e(t)\|_{L^\infty_t L_x^2(I_n\times\T)}^3) \right)
\left(\tau^\frac12 \| e(t)\|_{L^\infty_t L_x^2(I_n\times\T)}^6 + \tau^{-\frac12}\| e(t)\|_{L^\infty_t L_x^2(I_n\times\T)}^2+1\right)\notag\\
&\lesssim 
\tau + \| e(t)\|_{L^\infty_t L_x^2(I_n\times\T)}^2 + \| e(t)\|_{L^\infty_t L_x^2(I_n\times\T)}^9.
\end{align*} s
For $ \gamma\le \frac12$, the treatment is analogous to that in \eqref{est:R4V2}, so the details are omitted.
Using Lemma~\ref{eq45} (i), we have
\begin{align*}
&\quad \|R_{5,n}^*(s,x)\|_{L^\infty_sL^{2}_{x}(I_n\times\T)} \\
&\lesssim 
\|\mathcal{V}_n(s) - v^n\|_{L^\infty_s L^2_x(I_n\times\T)} 
\left(N \| \mathcal{V}_n(s) - v^n\|_{L_s^\infty L_x^2(I_n\times\T)}^2 +
N  \| e(t)\|_{L_t^\infty L_x^2(I_n\times\T)}^2 + N^{1-2 \gamma+} \| J^ \gamma u\|_{L_t^\infty H_x^ \gamma}\right)\\
&\lesssim 
\tau^{-\frac12} \| \mathcal{V}_n(s) - v^n\|_{L_s^\infty L_x^2(I_n\times\T)} 
\left( \| \mathcal{V}_n(s) - v^n\|_{L_s^\infty L_x^2(I_n\times\T)}^2 
+ \| e(t)\|_{L_t^\infty L_x^2(I_n\times\T)}^2 + \tau^{ \gamma-}\right)\notag\\
&\lesssim 
\left( \tau^{\gamma-} + \| e(t)\|_{L^\infty_t L_x^2(I_n\times\T)}^2 +
\| e(t)\|_{L^\infty_t L_x^2(I_n\times\T)}^3 \right)
\left(\tau^{\gamma-} + \tau \| e(t)\|_{L^\infty_t L_x^2(I_n\times\T)}^6 + \| e(t)\|_{L^\infty_t L_x^2(I_n\times\T)}^2\right)\notag\\
&\lesssim 
\tau^{2 \gamma-} +  \| e(t)\|_{L^\infty_t L_x^2(I_n\times\T)}^2 
+ \| e(t)\|_{L^\infty_t L_x^2(I_n\times\T)}^9.
\end{align*}
This finishes the proof of \eqref{R5-1}.
\end{proof}

\begin{rem}\label{remR35}
Combining Lemma~\ref{lem-E} with Lemmas~\ref{lem:R3}--\ref{lem:R5}, we obtain
\begin{align*}
&\sum_{i=3}^5\| \tst{it} R_i(0,t)\|_{E([0,T_1]\times \T)}
+ \sum_{n=0}^{L} \| R_i(t_n,t;v^n)\|_{L^\infty_t L_x^2(I_n\times\T)}
\\
\lesssim &\ 
B( \tau)(1+
\mathcal{Y}([0,T_1])^3) + \| e(t)\|_{L^\infty_t L_x^2([0,T_1]\times \T)}^2
+ \| e(t)\|_{L^\infty_t L_x^2([0,T_1]\times \T)}^9.
\end{align*}
\end{rem}

\begin{lemma}\label{w3}
Let $T_1\in (0,1]\cap (0,T]$.
There exists a constant
$C$ depending only on $\|u_0\|_{L^2}$ and $T$ such that
\begin{align}\label{est:R6}
\| \tst{it}R_6(0,t)\|_{E([0,T_1]\times\T)} &\le CT_1(\|e(t)\|_{L^\infty_t L_x^2([0,T_1]\times\T)}
+\|e(t)\|_{L^\infty_t L_x^2([0,T_1]\times\T)}^3).
\end{align}
\end{lemma}
\begin{proof}
Recall the definition of $R_6(0,t)$ in \eqref{def:R_6}. 
By Lemma~\ref{stri} (i), we have
\begin{align*}
\| \tst{it}R_6(0,t)\|_{E([0,T_1]\times\T)} &\lesssim 
\int_0^{T_1}
 \|\tst{it} \mathcal{L}( \mathcal{V}(s)) - \mathcal{L}(v(s))\|_{E([0,T_1]\times\T)} ds\\
&\lesssim 
T_1 \| \mathcal{L}( \mathcal{V}(s)) - \mathcal{L}(v(s))
\|_{L^\infty_s L^2_x([0,T_1]\times \T)}.
\end{align*}
Similarly to \eqref{est:L1}, we have
\begin{align*}
\|\mathcal{L}( \mathcal{V}(s)) - \mathcal{L}(v(s))\|_{L^2}\lesssim 
\| \mathcal{V}(s)-v(s)\|_{L^2}^3 + \| \mathcal{V}(s)-v(s)\|_{L^2},
\end{align*}
which completes the proof of \eqref{est:R6}.
\end{proof}

\begin{prop}\label{Prop-main} 
Let $N = \tau^{-\frac12}$. Then the following results hold.
\begin{itemize}
\item[(1)]
For $ \gamma\in (0,1]$, we have
\begin{align*}
\sum_{j=1}^6\| \tst{it}R_j(0,t)\|_{L^\infty_t L_x^2([0,T_1]\times\T)}
\lesssim&\
B(\tau)(1+ \mathcal{Y}(0,T_1)^3)+ \| e(t)\|_{L^\infty_t L_x^2([0,T_1]\times\T)}^2 \\
&\hspace{-2cm}
+ \| e(t)\|_{L^\infty_t L_x^2([0,T_1]\times\T)}^9 
+T_1(\|e(t)\|_{L^\infty_t L_x^2([0,T_1]\times\T)}+\|e(t)\|_{L^\infty_t L_x^2([0,T_1]\times\T)}^3).
\end{align*}
\item[(2)]
In particular, for $ \gamma\le \frac18$, the same estimate holds with the $ \| \cdot\|_{E([0,T_1]\times\T)}$ norm.
\begin{align*}
\sum_{j=1}^6\|\tst{it}R_j(0,t) \|_{E([0,T_1]\times\T)}
\lesssim &\ 
B(\tau)(1+ \mathcal{Y}(0,T_1)^3)+ \| e(t)\|_{L^\infty_t L_x^2([0,T_1]\times\T)}^2 
\\
&\hspace{-2cm}
+ \| e(t)\|_{L^\infty_t L_x^2([0,T_1]\times\T)}^9 +T_1(\|e(t)\|_{L^\infty_t L_x^2([0,T_1]\times\T)}+\|e(t)\|_{L^\infty_t L_x^2([0,T_1]\times\T)}^3).
\end{align*}
\end{itemize}
\end{prop}
\begin{proof}
The proof follows directly by combining the estimates from Lemma~\ref{R*}, Remark~\ref{rem:L8L2}, Remark~\ref{remR35} and Lemma~\ref{w3}.
\end{proof}

\section{Stability and error estimates}\label{sec:proofthm}
In this section, we present the proofs of Theorem \ref{thm:convergence} and Theorem \ref{fullydiscrete} by applying stability estimates using the Strichartz estimates, which relies crucially on the continuous form of the error equation given in \eqref{errs}. A standard bootstrap argument extends the local-in-time error estimates from a sufficiently small time interval $[0,T_0]$ to the full time interval $[0,T]$.

As noted in Remark~\ref{rem-fully}, the errors of both the semidiscrete scheme and the fully discrete scheme satisfy the same error equation in \eqref{errs},
but they differ in their initial values. 
For the semidiscrete scheme, the initial error vanishes, i.e., 
$e(0) = 0$, while for the fully discrete scheme the initial error satisfies $ \| e(0)\|_{L^2(\T)} \lesssim N_*^{- \gamma}$ 
with $N_*$ given by \eqref{chN*}. 
By this particular choice of $N_*$, the initial error for the fully discrete scheme obeys: 
\begin{align}\label{initial-error-L2}
\| e(0)\|_{L^2(\T)}\le B(\tau) .
\end{align}
Therefore, both schemes can be treated in a unified framework by assuming the initial bound in \eqref{initial-error-L2}.
%Therefore, we can establish error estimates for both semidiscrete and fully discrete schemes in a unified way by considering initial values satisfying the estimate in \eqref{initial-error-L2}. 

We distinguish two different cases: 
when $\frac18<\gamma\le 1$, the error is estimated in the $L^\infty_t L^2_x$ norm; 
when $\gamma \le \frac18$, we establish the estimate using the Strichartz norm.

\subsection{Case I: $ \frac18<\gamma\le 1$}
In this case, we directly take the norm $ \| \cdot\|_{L^\infty_t L_x^2([0,T_1]\times \T)}$ on both sides of \eqref{errs}, which yields
\begin{align}%\label{et1}
\|e(t)\|_{L^\infty_t L_x^2([0,T_1]\times \T)} &\lesssim \|e(0)\|_{L^2}
	+ \sum_{i=1}^6 \|\tst{it}R_i (0,t)\|_{L^\infty_t L_x^2([0,T_1]\times \T)}\notag\\
	\label{et2}
&\hspace{-2cm}+ \left\|\int_0^t  \tst{i(t-s)}\Big[ |  P_{\le N} { \mathcal{U}(s)}|^2 P_{\le N} { \mathcal{U}(s)} -  | P_{\le N} { u(s)}|^2  P_{\le N} { u(s)} \Big]\,ds\right\|_{L^\infty_t L_x^2([0,T_1]\times \T)}.
\end{align}
Applying Lemma~\ref{stri} (ii), along with the embeddings $L^2_t\hookrightarrow L_t^{\frac43}$, $H_x^{\frac38}\hookrightarrow L_x^8$, $W_x^{\frac18,4}\hookrightarrow L_x^8$, 
and H\"older's inequality in space, 
we estimate the last term as
\begin{align}\label{est:et2}\notag
\eqref{et2}&\lesssim \| |  P_{\le N} { \mathcal{U}(s)}|^2 P_{\le N} { \mathcal{U}(s)} -  | P_{\le N} { u(s)}|^2  P_{\le N} { u(s)} \|_{L^2_tL^\frac43_{x}([0,T_1]\times \T)}\\\notag
&\lesssim\| e(t)\|_{L^\infty_t L_x^2([0,T_1]\times \T)} \left( \| P_{\le N}e(t)\|_{L^4_tL^8_x([0,T_1]\times \T)}^2 
+ \| P_{\le N} u(t)\|_{L^4_tL^8_x([0,T_1]\times \T)}^2 \right)\\
&\lesssim N^{\frac34}\| e(t)\|_{L^\infty_t L_x^2([0,T_1]\times \T)}^3 + \| e(t)\|_{L^\infty_t L_x^2([0,T_1]\times \T)}\cdot 
\| J^{ \gamma} u\|_{L^4_{t,x}([0,T_1]\times\T)}^2.
\end{align}
We emphasize that the condition $ \gamma>\frac18$ is crucial for deriving the above estimates.
We proceed to estimate $\mathcal{Y}([0,T_1])$, which is required in Proposition~\ref{Prop-main}. 
This involves decomposing $\mathcal{Y}([0,T_1])$ into two parts and estimating each separately:
\begin{align}\label{est:Y0}
\mathcal{Y}([0,T_1]) &\le \tau^{\frac16} \| J^{ \gamma -}P_{\le N} (u^n - u(t_n))\|_{l_n^6L^6_x} + \tau^{\frac16} \| J^{ \gamma-} P_{\le N} u(t_n)\|_{l_n^6L^6_x}.
\end{align}
To estimate the second term, we apply Duhamel’s formula and Lemma~\ref{lem:kato-Ponce}, allowing the estimate to be decomposed into linear and nonlinear components:
\begin{align*}
&\tau^{\frac16} \| J^{ \gamma-} P_{\le N} u(t_n)\|_{l_n^6L^6_x}
= \| J^{ \gamma-} P_{\le N} u(t_n)\|_{l_n^6L_{t,x}^6(I_n\times \T)}\\
\lesssim&\ \| J^{ \gamma-} P_{\le N} \tst{i(t_n-t)}  u(t)\|_{l^6_nL^6_{t,x}(I_n\times \T)} +
\Big\| J^{ \gamma-}P_{\le N}\int_{t}^{t_n} \tst{i(t_n-s)} [|u(s)|^2u(s)] ds\Big\|_{l_n^6L^6_{t,x}(I_n\times \T)}.
\end{align*}
Using \eqref{lem31-0}, Corollary~\ref{cor:3-8} and the embedding $H^\frac13\hookrightarrow L^6$, we derive
\begin{align*}
\tau^{\frac16} \| J^{ \gamma-} P_{\le N} u(t_n)\|_{l_n^6L^6_x}
\lesssim&\ \| J^{ \gamma-} P_{\le N} u(t)\|_{L^6_{t,x}([0,T_1]\times \T)} 
+ N^{\frac13}
\Big\| \int_{t_n}^ t\|J^{ \gamma-}[|u|^2u]\|_{L^2(\T)} \Big\|_{l^\infty_n L^\infty_t(I_n)}\\
\lesssim&\ \| J^{ \gamma-} P_{\le N} u(t)\|_{L^6_{t,x}([0,T_1]\times \T)} 
+ \tau^{\frac12}N^{\frac13} \|J^{ \gamma-}u\|_{L^6_{t,x}(I_n\times \T)}^3
\lesssim 1.
\end{align*}
Combining this estimate with \eqref{est:Y0} yields
\begin{align}\label{bdY2}
\mathcal{Y}([0,T_1])
&\lesssim N^{\frac13+ \gamma} \| e(t)\|_{L^\infty_t L_x^2([0,T_1]\times \T)} + 1.
\end{align}
By substituting $N = \tau^{-\frac12}$ and applying \eqref{est:et2}--\eqref{bdY2} together with Proposition~\ref{Prop-main}, we obtain
\begin{align*}
\|e(t)\|_{L^\infty_t L_x^2([0,T_1]\times \T)} 
& \lesssim  \|e(0)\|_{L^2}+  B(\tau) + 
\tau^{-\frac12-\frac32 \gamma}B(\tau) \| e(t)\|_{L^\infty_t L_x^2([0,T_1]\times \T)}^3\\
&\quad+  \big(T_1+\| J^{ \gamma} u\|^2_{L^4_{t,x}([0,T_1]\times\T)}\big) \| e(t)\|_{L^\infty_t L_x^2([0,T_1]\times \T)}\\
&\quad+ \| e(t)\|_{L^\infty_t L_x^2([0,T_1]\times \T)}^2 + \| e(t)\|_{L^\infty_t L_x^2([0,T_1]\times \T)}^9.
\end{align*}
By Lemma \ref{soluest}, for any fixed $\delta_0$, there exists $T_0$ such that for all $T_1\in (0,T_0]$, we have
\begin{align}\label{choiceT1}
T_1+\|J^\gamma u\|_{L^4_{t,x}([0,T_1]\times\T)}
  +    \|J^{\gamma-} u\|_{L^6_{t,x}([0,T_1]\times\T)}
    \le \delta_0.
\end{align}
Hence, choosing $ \delta_0$ sufficiently small and applying the above estimate, we obtain 
%for  any $T_1\in(0,T_0]$, we have
 for some constant $C\ge 1$, 
\begin{align}\label{etLinfL2}
\|e(t)\|_{L^\infty_t L_x^2([0,T_1]\times \T)} 
&\le C \big( \| e(0)\|_{L^2(\T)} + B(\tau)+ \tau^{-\frac12-\frac32 \gamma} B( \tau) \| e(t)\|_{L^\infty_t L_x^2([0,T_1]\times \T)}^3\notag\\
&\qquad+  \| e(t)\|_{L^\infty_t L_x^2([0,T_1]\times \T)}^2 + \| e(t)\|_{L^\infty_t L_x^2([0,T_1]\times \T)}^9 \big).
\end{align}
Note that $\| e(0)\|_{L^2(\T)}\le B( \tau)$. We now prove, 
by contradiction, that
\begin{equation}
\label{etres}
\| e(t)\|_{L^\infty_t L_x^2([0,T_0]\times \T)} \le 4CB( \tau).
\end{equation}
Suppose instead that 
\begin{equation*}
\| e(t)\|_{L^\infty_t L_x^2([0,T_0]\times \T)} > 4CB( \tau).
\end{equation*}
Since $e\in C([0,T],L^2(\T))$, the function $\| e(t)\|_{L^\infty_t L_x^2([0,T_1]\times \T)}$ is continuous with respect to $T_1$ and vanishes at $T_1=0$.
Thus, there exists some $T_1\in (0,T_0)$ such that 
\begin{equation*}
\| e(t)\|_{L^\infty_t L_x^2([0,T_1]\times \T)} = 4CB( \tau).
\end{equation*}
On the other hand, we can choose $ \tau_0$ such that for all $ \tau\in (0, \tau_0)$, the following inequality holds:
\begin{align}\label{stdbs1}
0 > -2B( \tau) + \tau^{-\frac12-\frac32 \gamma} B( \tau)(4CB(\tau))^3 +  (4CB(\tau))^2 + (4CB(\tau))^9,
\end{align}
which contradicts the bound \eqref{etLinfL2}.
Therefore, the assumption must be false and we conclude that \eqref{etres} holds.

To extend the local-in-time bound to any fixed $T<\infty$, 
we partition the time interval as
%For any fixed $T<\infty$, let $K = \lfloor\frac{T}{T_0}\rfloor$, and perform the following decomposition
\begin{align}\label{decompT}
[0,T] = [0,T_0]\cup [T_0,2T_0] \cdots \cup [KT_0,T],
\quad \text{where } K = \lfloor\frac{T}{T_0}\rfloor.
\end{align}
For each subinterval, we shift the time origin to $jT_0$ and define
$ E_j(T_1) = \|e(t)\|_{L^\infty_t L_x^2([jT_0,jT_0+T_1]\times \T)}$.
Then, by the same argument as in the local case, for any $T_1\in (0,T_0]$, we obtain the following estimate
\begin{align*}
E_j(T_1)& \le C\big( \|e(jT_0)\|_{L^2}+B(\tau)
+ \tau^{-\frac12-\frac32 \gamma}B(\tau) E_j^3(T_1)
+ E_j^2(T_1) + E_j^9(T_1)\big).
\end{align*}
Applying a bootstrap argument on each subinterval, we deduce the recursive bound
\begin{align*}
E_j(T_0) \le 2C (E_{j-1}(T_0)+B( \tau)). 
\end{align*}
Iterating this inequality and using the initial estimate $E_0(T_0) \le 4CB( \tau)$, we obtain
\begin{align}\label{errBnd}
\| e(t)\|_{L^\infty_t L_x^2([0,T]\times \T)} \le (4C)^{K+1} B(\tau).
\end{align}

\subsection{Case II: $ \gamma\le \frac18$} 
In this case, we directly take the norm $ \| \cdot\|_{E([0,T_1]\times \T)}$ on both sides on \eqref{errs} which yields
%In this case, we apply $ \| \cdot\|_{E([0,T_1]\times \T)}$ to the error equation \eqref{errs} and derive that
\begin{align}\label{e-case-2} 
\notag
 \|e(t)\|_{E([0,T_1]\times \T)} 
&\lesssim  \|e(0)\|_{L^2(\T)} 
+\|e(t)\|_{L^4_{t,x}([0,T_1]\times \T)}
\big(\|e(t)\|_{L^4_{t,x}([0,T_1]\times \T)}^2
+\|u\|_{L^4_{t,x}([0,T_1]\times \T)}^2 \big)\\\notag
&\quad+ B(\tau)(1+ \mathcal{Y}(0,T_1)^3)
+ \| e(t)\|_{L^\infty_t L_x^2([0,T_1]\times \T)}^2 + \| e(t)\|_{L^\infty_t L_x^2([0,T_1]\times \T)}^9\\
&\quad +T_1(\|e(t)\|_{L^\infty_t L_x^2([0,T_1]\times \T)}+\|e(t)\|_{L^\infty_t L_x^2([0,T_1]\times \T)}^3).
 \end{align}
By Lemma \ref{soluest}, for any fixed $\delta_0$, there exists $T_0$ such that the following result holds for $T_1\in (0,T_0]$: 
\begin{align}\label{choiceT1-2}
T_1+\|J^\gamma u\|_{L^4_{t,x}([0,T_1]\times\T)}
  +    \|J^{\gamma-} u\|_{L^6_{t,x}([0,T_1]\times\T)}
    \le \delta_0.
\end{align}
Accordingly, \eqref{e-case-2} reduces to  
\begin{align*} 
 \|e(t)\|_{E([0,T_1]\times \T)} &\lesssim \|e(0)\|_{L^2(\T)} 
+ B(\tau)\mathcal{X}(0,T_1)
\big[ (B(\tau)\mathcal{X}(0,T_1))^2+ \delta_0^2 +\delta_0\big]\\
&\quad+ B(\tau)(1+ \mathcal{Y}(0,T_1)^3)
+  (B(\tau)\mathcal{X}(0,T_1))^2 +  (B(\tau)\mathcal{X}(0,T_1))^9\\
&\lesssim B( \tau) \Big[
1+ X_0 +  \mathcal{Y}(0,T_1)^3 
+ \mathcal{X}(0,T_1) \Big((B( \tau)\mathcal{X}(0,T_1))^2+ \delta_0+ \delta_0^2\\
&\quad+B( \tau)\mathcal{X}(0,T_1)
+(B( \tau)\mathcal{X}(0,T_1))^8\Big)
\Big],
\end{align*}
with $ X_0=B(\tau)^{-1} \|e(0)\|_{L^2}$. 
Therefore, by choosing a sufficiently small constant $\delta_0$, we obtain the following result for $T_1\in (0,T]$: 
\begin{align}\label{x}
    \mathcal{X}([0,T_1]) \lesssim 1+X_0+ \mathcal{Y}(0,T_1)^3 
+B( \tau)\big(\mathcal{X}(0,T_1)^2 + \mathcal{X}(0,T_1)^9\big).
\end{align}

In view of the definition of $\mathcal{Y}(0,T_1)$ in \eqref{defY}, we need the following estimate of $\mathcal{U}$ to in the estimation of $\tau^\frac16\|J^{\gamma-} P_{\le N} u^n\|_{l_n^6L^6_x}$. 
\begin{lemma}\label{u}
Let $\gamma\in(0,1]$, $N = \tau^{-\frac12}$, $T_1\in(0,T_0]$ and
suppose $u_0\in H^\gamma$.
Then there exists a constant $C$, independent of $\tau$, such that
\begin{align*}
\|J^\gamma P_{\le N} \mathcal{U}\|_{L^4_{t,x}([0,T_1]\times \T)} 
+ \|J^{\gamma-} P_{\le N} \mathcal{U}\|_{L^6_{t,x}([0,T_1]\times \T)} \le C (\delta_0+ \tau^{-\frac\gamma2} B(\tau) \mathcal{X}([0,T_1])).
\end{align*}
\end{lemma}
\begin{proof}
Combining Lemma~\ref{bound}, Lemma~\ref{soluest}, and the estimate \eqref{choiceT1}, and applying the triangle inequality, we obtain
\begin{align*}
&\|J^\gamma P_{\le N} \mathcal{U}\|_{L^4_{t,x}([0,T_1]\times \T)}
+ \|J^{\gamma-} P_{\le N} \mathcal{U}\|_{L^6_{t,x}([0,T_1]\times \T)} \\
\lesssim&\ \|J^\gamma u\|_{L^4_{t,x}([0,T_1]\times \T)}
+ \|J^{\gamma-} u\|_{L^6_{t,x}([0,T_1]\times \T)} 
+ \|J^\gamma P_{\le N} e(t)\|_{L^4_{t,x}([0,T_1]\times \T)} 
+ \|J^{\gamma-} P_{\le N} e(t)\|_{L^6_{t,x}([0,T_1]\times \T)}\\
\lesssim&\ \delta_0+ \tau^{-\frac\gamma2} B(\tau) \mathcal{X}([0,T_1]).
\end{align*}
This completes the proof.
\end{proof}

Since $u^n$ differs from $\mathcal{U}(t)$, $t\in I_n$, by a small quantity as indicated in \eqref{nv2}, 
we can estimate $\tau^\frac16\|J^{\gamma-} P_{\le N} u^n\|_{l_n^6L^6_x}$ using \eqref{nv2} together with Lemma \ref{u}. 
This yields the following bound for $\mathcal{Y}([0,T_1])$. 

\begin{lemma}\label{lemma:Y0T1}
 Let $\gamma\in(0,1]$, $N = \tau^{-\frac12}$, $T_1\in(0,T_0]$  and assume $u_0\in H^\gamma$.
Then there exists a constant
$C$, independent of $\tau$, such that
\begin{align}\label{y}
\mathcal{Y}([0,T_1])\le C\Big[ \delta_0
+\tau^{\gamma-}
+\tau^{\gamma-}\mathcal{X}([0,T_1])^9 + \tau^{\gamma-} \mathcal{Y}([0,T_1])^3\Big].
\end{align}
\end{lemma}
   \begin{proof}
From \eqref{nv2}, we have the formula
\begin{align*}
P_{\le N}  u^n&=\tst{i(t_n-t)} P_{\le N} \mathcal{U}(t) 
     +i\int_{t_n}^t
    \tst{i(t_n-s)}P_{\le N}\Big[ | P_{\le N} {  \mathcal{U}(s)}|^2 
    \cdot P_{\le N} {  \mathcal{U}(s)}\Big]\,ds\\
&\quad  -\tst{it_n} P_{\le N}\Big(\int_{t_n}^t \mathcal{L}( \mathcal{V}_n(s)) ds - \sum_{i=3}^5 R_i(t_n,t;v^n)\Big).
\end{align*}
Taking the $L_{t, x}^6(I_n\times\T)$-norm of both sides and 
applying Lemma~\ref{stri}~(ii), we obtain
\begin{align*}
&\tau^{\frac{1}{6}}\left\|J^{\gamma-} P_{\leq N} u^n\right\|_{L_x^6}=  \left\|J^{\gamma-} P_{\leq N} u^n\right\|_{L_{t,x}^6\left(I_n\times\T\right)} 
\leq \left\|J^{\gamma-} \mathrm{e}^{i\left(t_n-t\right) \partial_x^2} P_{\leq N}\mathcal{U}(t)\right\|_{L_{t, x}^6(I_n\times\T)}  \\
&\quad+\left\|J^\gamma P_{\le N}\mathcal{U}(t)\right\|_{L_{t, x}^4(I_n\times\T)}^3
+\Big\|\mathrm{e}^{i t_n \partial_x^2} J^{\gamma-} P_{\le N}\Big(\int_{t_n}^t \mathcal{L}( \mathcal{V}_n(s)) ds - \sum_{i=3}^5 R_i(t_n,t;v^n)\Big)\Big\|_{L_{t, x}^6(I_n\times\T)}.
\end{align*}
Utilizing the embedding $H^{\frac13}\hookrightarrow L^6$ and Bernstein's inequality, the last term is controlled by
\begin{align*}
&\tau^{\frac{1}{6}} N^{\frac{1}{3}+\gamma-}
\Big\| \int_{t_n}^t \mathcal{L}( \mathcal{V}_n(s)) ds - \sum_{i=3}^5 R_i(t_n,t;v^n) \Big\|_{L_t^{\infty} L_x^2\left(I_n\times\T\right)}\\
&\lesssim \tau^{\frac{1}{6}} N^{\frac{1}{3}+\gamma-} 
\Big( \tau \|  \mathcal{V}_n(t)\|_{L_t^\infty L_x^2(I_n\times\T)}^3 
+ \sum_{i=3}^5 \| R_i(t_n,t;v^n)\|_{L_t^\infty L_x^2(I_n\times\T)}\Big).
\end{align*}
%According to the definition of $\mathcal{X}([0,T_1])$ 
Combining the above estimates with Corollary~\ref{cor:3-8}, we obtain a bound for $\tau^{\frac{1}{6}}\left\|J^{\gamma-} P_{\leq N} u^n\right\|_{L_x^6}$.
Taking the $l_n^6$ norm yields
\begin{align*}
\tau^{\frac{1}{6}}\left\|J^{\gamma-} P_{\leq N} u^n\right\|_{l^6_n L_x^6}
& \lesssim  \left\|J^{\gamma-}P_{\leq N} \mathcal{U}(t)\right\|_{L_{t, x}^6\left(\left[0,T_1\right]\times \T\right)}
+\left\|J^\gamma P_{\leq N}\mathcal{U}(t)\right\|_{L_{t, x}^4\left(\left[0,T_1\right]\times \T\right)}^3 \\
& + \tau^{\frac56-\frac \gamma2+} \sup_n \|  \mathcal{V}_n(t)\|_{L_t^\infty L_x^2(I_n\times \T)}^3 
+ \tau^{-\frac \gamma2+}
\sum_{i=3}^5\sum_{n=0}^{L} \| R_i(t_n,t;v^n)\|_{L_t^\infty L_x^2(I_n\times \T)}.
\end{align*}
The first two terms are controlled via Lemma~\ref{u}, 
and the last term is estimated using Remark~\ref{remR35}.
For the third term, applying the bound on $\mathcal{V}_n(t)$, we obtain
\begin{align*}
\tau^{\frac56-\frac \gamma2+} \|  \mathcal{V}_n(t)\|_{L^\infty_t L_x^2(I_n\times \T)}^3 
\lesssim 
\tau^{\frac56-\frac \gamma2+}  (1+ \|  e(t)\|_{L^\infty_t L^2_x(I_n\times \T)})^3
\lesssim \delta_0  + (B( \tau) \mathcal{X}([0,T_1]))^3.
\end{align*}
Combining all contributions, we arrive at the bound for 
$\mathcal{Y}([0,T_1])$:
\begin{align*}
\mathcal{Y}([0,T_1])&\lesssim 
\delta_0
+ \tau^{-\frac \gamma2} B( \tau) \mathcal{X}([0,T_1])
+ \tau^{-\frac32 \gamma} (B( \tau) \mathcal{X}([0,T_1]))^3\\
&\quad + \tau^{-\frac \gamma2+}\left( B(\tau)(1+ \mathcal{Y}([0,T_1])^3)+   (B( \tau) \mathcal{X}([0,T_1]))^2 
+  (B( \tau) \mathcal{X}([0,T_1]))^9\right)\\
&\lesssim 
\delta_0+ \tau^{\gamma-} 
\big( \mathcal{X}([0,T_1])+ \mathcal{X}([0,T_1])^3 + 1+ \mathcal{Y}([0,T_1])^3 + \mathcal{X}([0,T_1])^2 + \mathcal{X}([0,T_1])^9\big)\\
&\lesssim 
\delta_0 + \tau^{\gamma-} 
(1+ \mathcal{X}([0,T_1])^9 + \mathcal{Y}(0,T_1)^3).
\end{align*}
This completes the proof of Lemma \ref{lemma:Y0T1}. 
\end{proof}
Combining the estimates in \eqref{x} and \eqref{y}, we obtain the following system for $T_1\in(0,T_0]$: 
\begin{align}\label{bs:X}
&\mathcal{X}([0,T_1]) \le C_1\Big( 1+X_0+ \mathcal{Y}([0,T_1])^3 
+B( \tau) \Big(\mathcal{X}([0,T_1])^2 + \mathcal{X}([0,T_1])^9\Big)\Big),\\
\label{bs:Y}
&\mathcal{Y}([0,T_1])\le C_2
\Big(\delta_0 +\tau^{\gamma-}+\tau^{\gamma-}\mathcal{X}([0,T_1])^9 + \tau^{\gamma-} \mathcal{Y}([0,T_1])^3\Big) . 
\end{align}
%where $X_0\le 1$. 
By a bootstrap argument (outlined in the appendix), there exist $T_0>0$ and $ \tau_0>0$ sufficiently small such that both 
$\mathcal{X}([0,T_0])$ and $\mathcal{Y}([0,T_0])$ remain bounded. 
This yields the desired error estimates on the short time interval $[0,T_0]$. 
For any fixed $T<\infty$, repeating the argument in \eqref{decompT}--\eqref{errBnd} and setting 
$ E_j(T_1) = \mathcal{X}([jT_0,jT_0+T_1])$, 
we obtain the recursive estimate: 
\begin{align*}
E_{j+1}(T_0)\le 2C_1(2+E_j(T_0)),\quad E_0(T_0)\le 6C_1.
\end{align*}
Thus, by induction, we can prove that $E_{j+1}(T_0)\le (6C_1)^{j+1}$ and 
\begin{align*}
\| e(t)\|_{L^\infty_t L_x^2([0,T]\times\T)}\le (6C_1)^{K+1} B( \tau).
\end{align*}
This completes the proof of Theorems \ref{thm:convergence} and \ref{fullydiscrete}. 
\qed 
\bigskip\bigskip

\section{Numerical experiments} \label{sec:numerical}

In this section, we present numerical experiments to validate the theoretical convergence rates and highlight the effectiveness of the proposed algorithm for solving nonlinear Schr\"{o}dinger (NLS) equations with rough initial data. 
We focus on two cases: verifying theoretical convergence orders and solving NLS equations with discontinuous initial values. %Specifically, we first verify the sharpness of our theoretical convergence estimates for initial data in $H^\gamma$, and subsequently compare our method with several well-established methods for a challenging low-regularity problem (discontinuous initial data), demonstrating the substantial computational superiority of our approach.

\subsection{Verification of the theoretical convergence results}
We first consider the NLS equation in \eqref{model} with $\lambda=1$ and the initial value 
\begin{align*}
u_0(x) = c \sum_{0 \neq k \in \mathbb{Z}} |k|^{-0.501 - \gamma} a_k \mathrm{e}^{ikx},
\end{align*}
where $\{a_k\}$ is a sequence of independent random variables uniformly distributed in $[0,1]$, and the normalization constant $c$ is chosen so that $\|u_0\|_{H^\gamma} = 1$. 
This construction ensures $u_0 \in H^\gamma$ and $u_0 \notin H^{\gamma+0.001}$, providing initial data with precisely controlled regularity.

We compare the proposed fully discrete method (RFS method, defined in \eqref{HQ1}) with several established numerical methods under the common CFL-type condition $\tau = \mathcal{O}(N^{-2})$, where $N$ represents spatial degrees of freedom. Specifically, these methods include the Crank-Nicolson method:
\begin{align}\label{eq:CN}
	i\frac{u^{n+1}_N-u^n_N}{\tau}+\frac{1}{2}\left(\partial_{x}^2u^{n+1}_N+\partial_{x}^2u^{n}_N\right)=\frac{1}{2}\left[P_{\leq N}\big(|u^{n+1}_N|^2u^{n+1}_N\big)+P_{\leq N}\big(|u^{n}_N|^2u^{n}_N\big)\right],
\end{align}
the splitting methods:
\begin{align}
	u_N^{n+1}&=P_{\leq N} \tst{\frac{i}2\tau} \mathcal{N}_\tau \big[P_{\leq N} \tst{\frac{i}2\tau}u^n_N \big] \quad &&\mbox{(Strang splitting)}\label{eq:strang}\\
	u_N^{n+1} &=P_{\leq N} \tst{i\tau} \mathcal{N}_\tau \big[ P_{\leq N} u_N^n \big]\quad &&\mbox{(Lie splitting)}\label{eq:Lie}
\end{align}
where $\mathcal{N}_\tau(\phi)=\fe^{-i\tau|\phi|^2}\phi$, the classical exponential integrator method (referred to as \texttt{ExpInt})
\begin{align}\label{eq:expint}
	u^{n+1}_N=\tst{i\tau}\left[u^n_N-i\tau P_{\leq N}\left((u^n_N)^2\varphi(-2i\tau\partial_{x}^2)\bar{u}^n_N\right)\right]\quad\text{with}\quad \varphi(z)=\frac{e^z-1}{z},
\end{align}
the low-regularity integrator proposed in \cite{LW2021NM} (referred to as \texttt{LRI-1})
\begin{align}\label{eq:LRI-1}
	u^{n+1}_N=\Psi(u^n_N), \quad \text{with $\Psi$ defined in (2.9) of  \cite{LW2021NM}}.
\end{align}

As discussed in subsection~\ref{subsec:fully_discrete}, the overall computational cost of the proposed fully discrete RFS method \eqref{HQ1} is of the order $\mathcal{O}(N_* \log(N_*) + \tau^{-1} N_{\tau} \log(N_{\tau}))$. Under the parameter choices $N_*$ given in \eqref{chN*} and $N_{\tau} = N$, the cost of the proposed method is comparable to that of pre-existing methods \eqref{eq:CN}-\eqref{eq:LRI-1}.

\begin{figure}[ht!]\centering
\psfig{figure=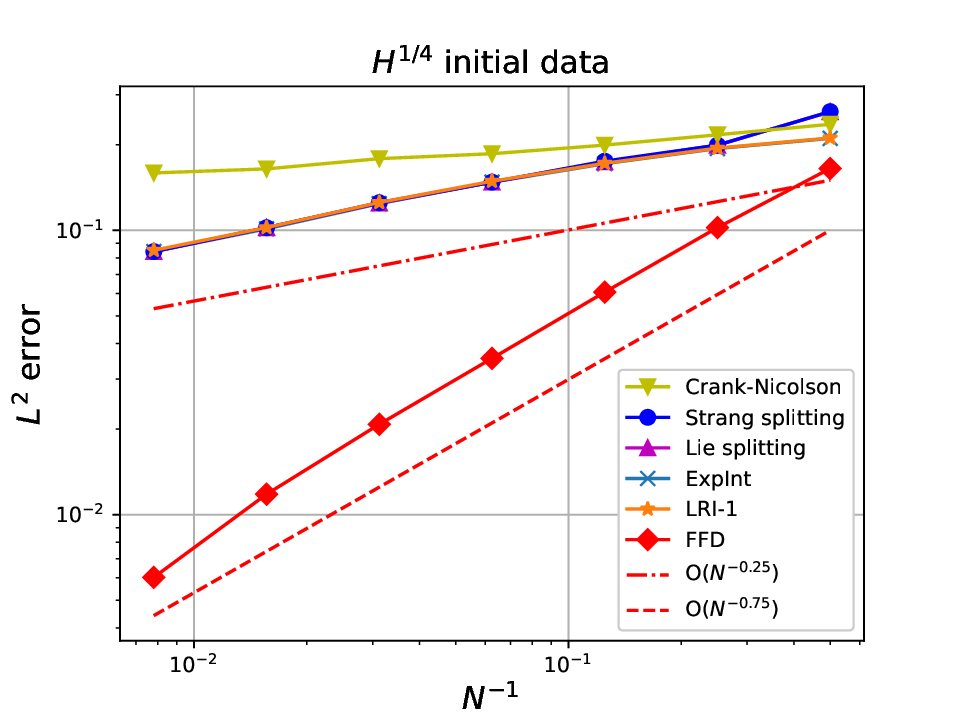,height=6.5cm,width=7.5cm}\quad
\psfig{figure=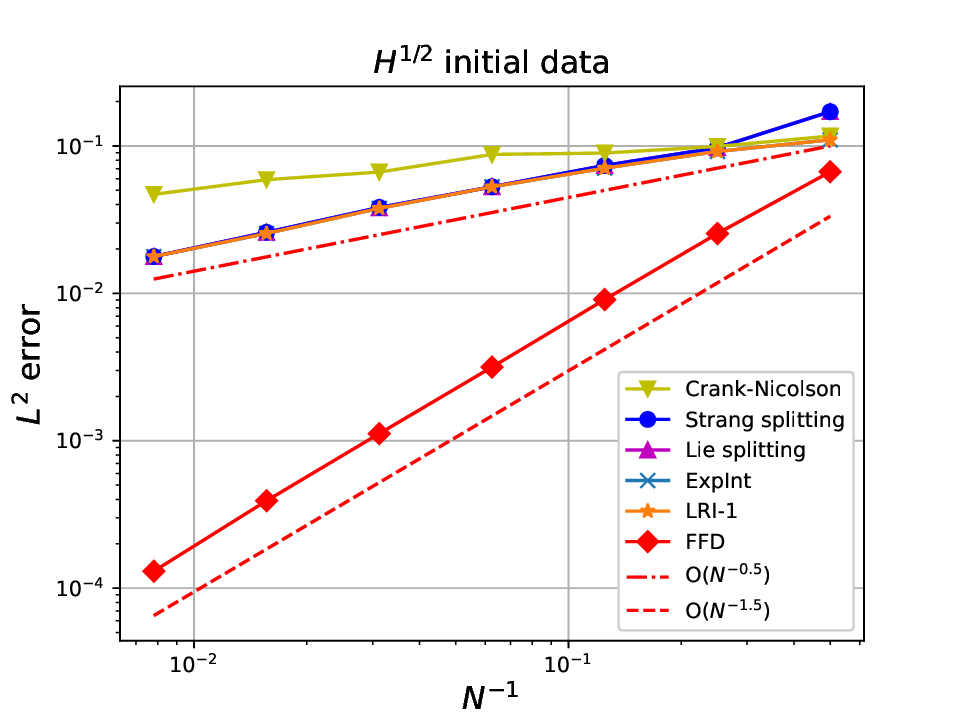,height=6.5cm,width=7.5cm}\\
\vspace{0.5cm}
\psfig{figure=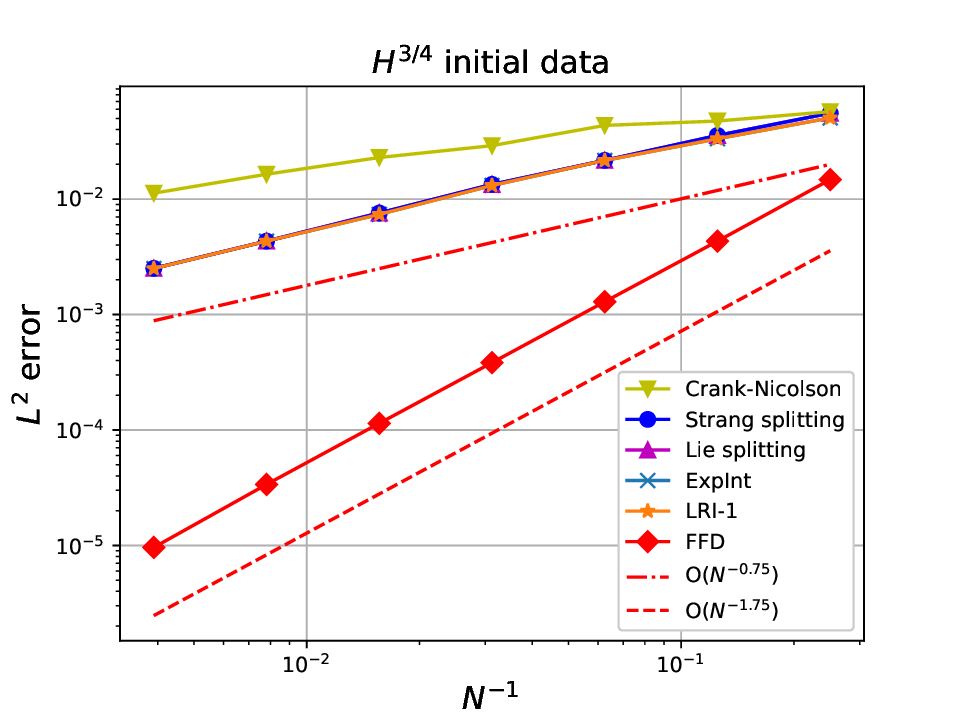,height=6.5cm,width=7.5cm}\quad
\psfig{figure=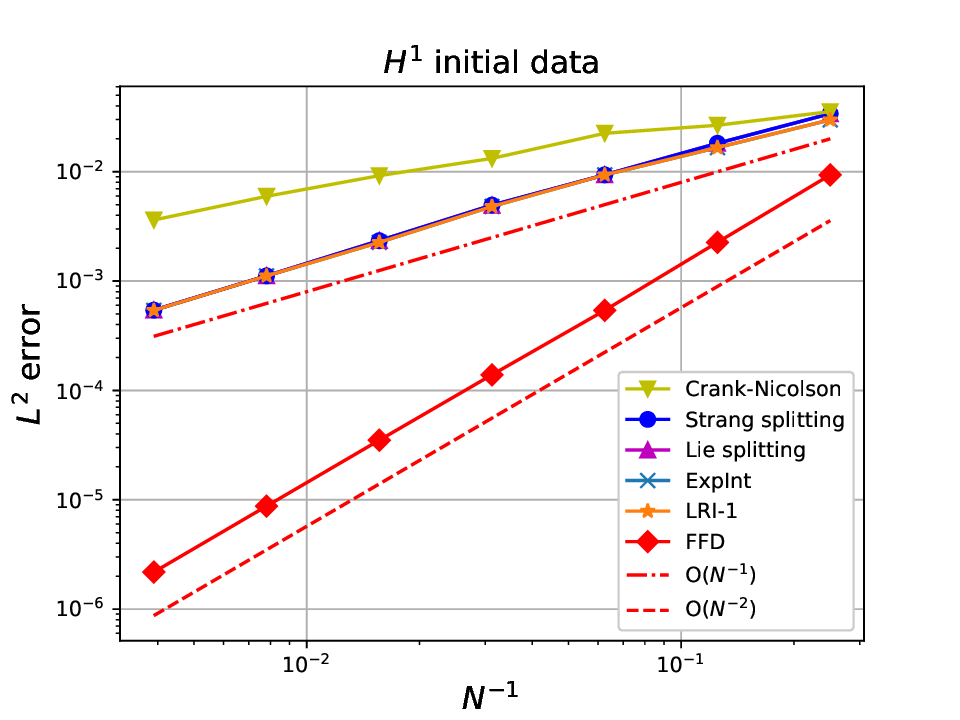,height=6.5cm,width=7.5cm}
	\caption{$L^2$ errors of several different methods at $T=1$ for $H^{\gamma}$ initial data.}
	%Relative $L^2$ errors of numerical solutions by employing 
	%the filtered Lie splitting, the filtered Strang splitting,
	%the modified splitting and proposed scheme in this work 
	%at $T=1$ for various different $\tau$, with $\tau^*=2^{-22}$ for computation of the reference solution.}
	\label{fig:com}
\end{figure}

Figure~\ref{fig:com} shows the $L^2$ errors produced by the proposed method, in comparison with several existing schemes. 
The reference solution is computed by the proposed method with sufficiently large $N$. 
Numerical results confirm that our method achieves significantly higher-order convergence for approximating rough solutions below $H^1$, aligning closely with theoretical predictions from Theorem~\ref{fullydiscrete}. Specifically, for initial data $u_0\in H^\gamma$, our method exhibits convergence rates of $\mathcal{O}(N^{-3\gamma+})\sim\mathcal{O}(\tau^{\frac{3}{2}\gamma-})$ for $\gamma \in (0, \frac{1}{2}]$, and $\mathcal{O}(N^{-1-\gamma+})\sim\mathcal{O}(\tau^{\frac{1+\gamma}{2}-})$ for $\gamma \in (\frac{1}{2}, 1]$.

\subsection{Comparison of methods for solving problems with discontinuous initial data}
To further demonstrate the remarkable efficiency of our proposed algorithm, we focus on a particularly challenging low-regularity problem: the NLS equation with discontinuous initial data. Specifically, we consider the NLS equation \eqref{model} with $\lambda = 1$ and discontinuous initial data
\begin{align}\label{eq:dis_initial}
	u^0(x)=\left\{\begin{array}{l}
		{\displaystyle -1,\quad\, \text{for}\;x\in[\frac{\pi}{2},\frac{3\pi}{2}),}\\[2mm]
		{\displaystyle 1,\qquad \text{for}\;x\in[0,\frac{\pi}{2})\cup[\frac{3\pi}{2},2\pi),}
	\end{array}\right.
\end{align}
which belongs to $H^{\frac{1}{2}-}$ and thus represents a classical example in the numerical analysis of low-regularity integrators. 

\begin{figure}[!htbp]
	\centering
	\subfigure[Numerical solutions of the proposed method for different $N$]{\includegraphics[width=7.5cm,height=6.5cm]{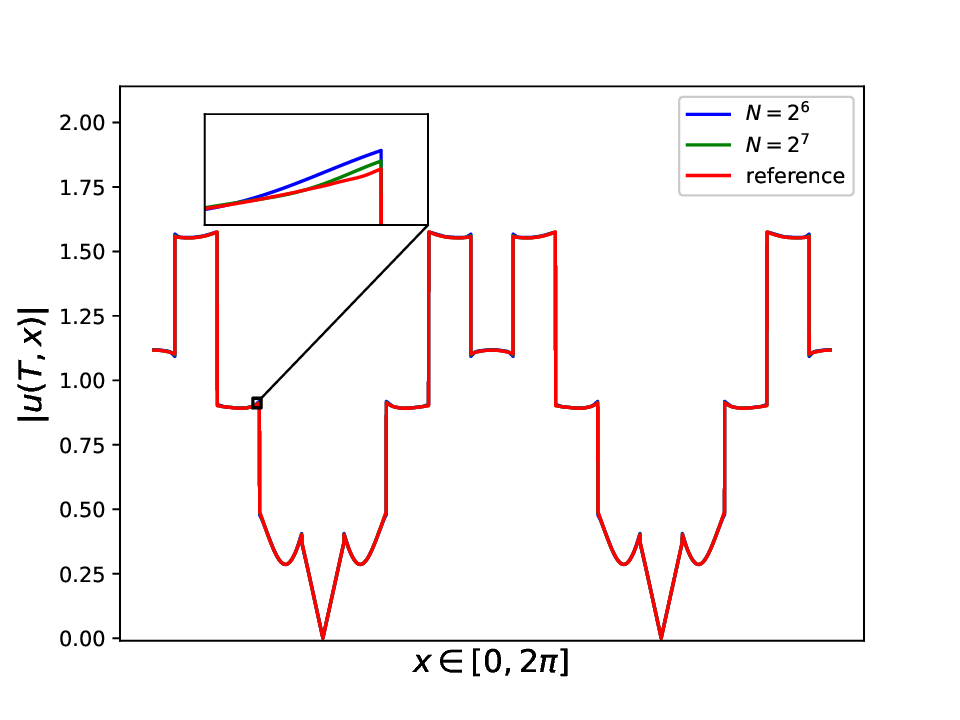}}
	\qquad
	\subfigure[Numerical solutions of different methods]{\includegraphics[width=7.5cm,height=6.5cm]{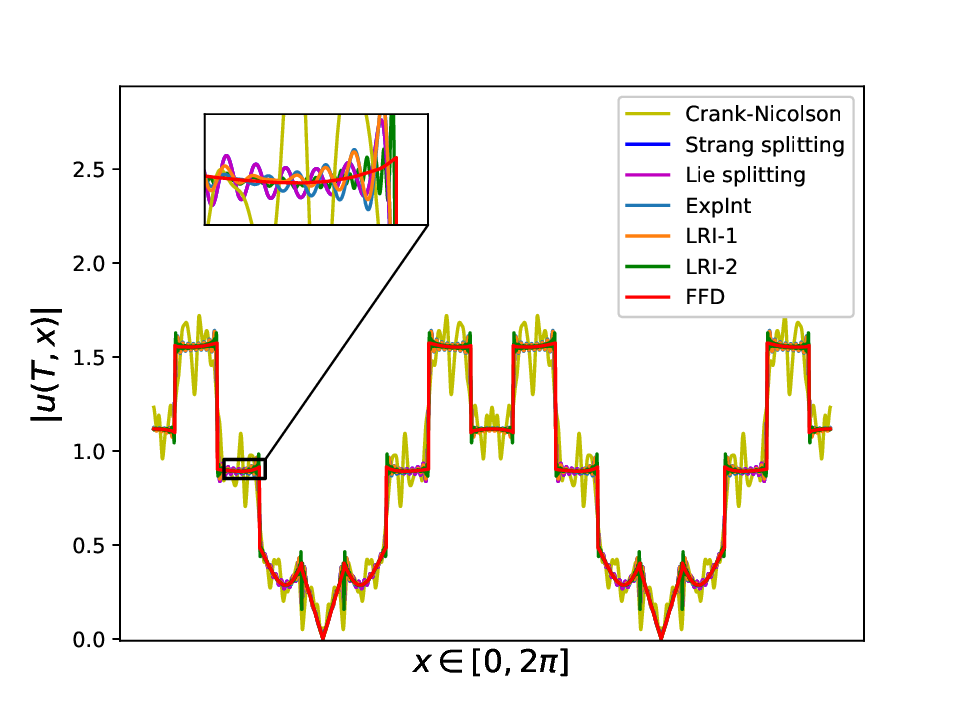}}
	\vfill
	\centering
	\subfigure[Error vs $N^{-1}$ for the discontinuous solution ]{\includegraphics[width=7.5cm,height=6.5cm]{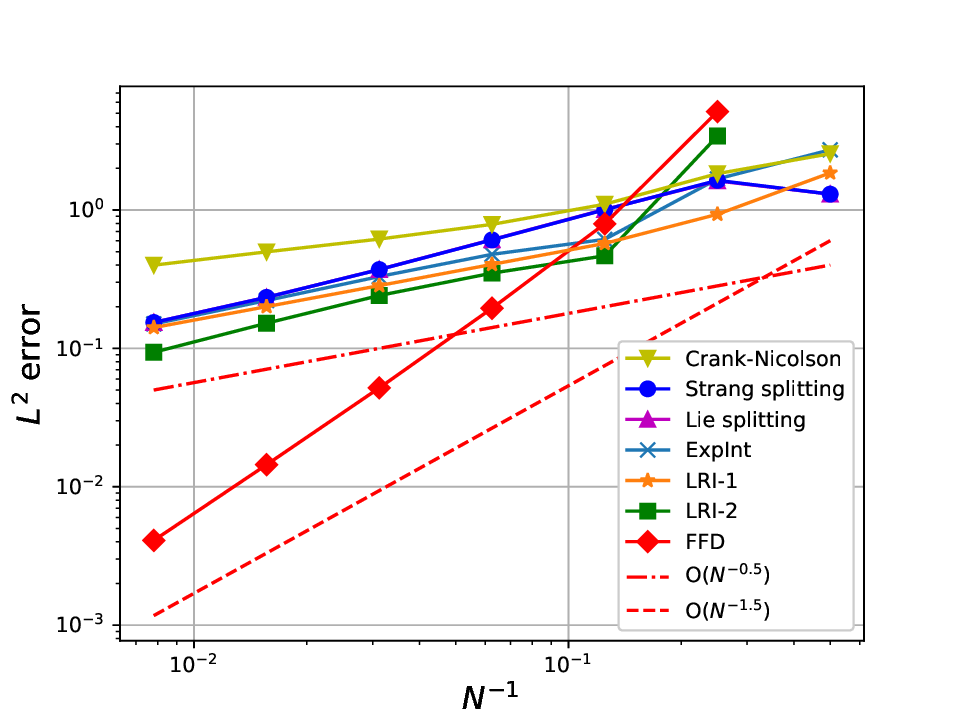}}
	\qquad
	\subfigure[Error vs CPU time for the discontinuous solution]{\includegraphics[width=7.5cm,height=6.5cm]{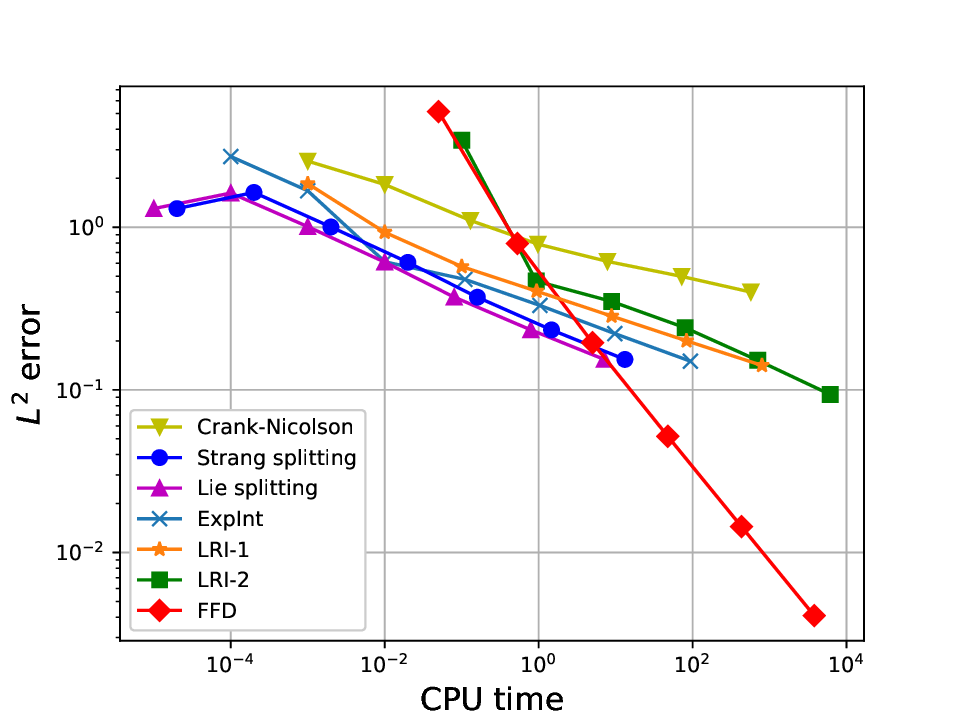}}
	\caption{Comparison of several methods for computing the discontinuous solution.}
	\label{fig:3}
\end{figure}

In Figure~\ref{fig:3}(a), we compare the numerical solutions obtained using the proposed method for different choices of the low-frequency truncation constant, $N_\tau$, at the final time $T = \frac{33\pi}{32}$. 
Specifically, we set $N_\tau = N$, $\tau = T / (4N^2)$, and $N_* = \tau^{-\frac{3}{2}}$ in \eqref{HQ1}. 
Numerical solutions are computed for $N = 2^6$ and $N = 2^7$, and these are compared with a reference solution obtained from \eqref{HQ1} with a sufficiently large $N$.
The results show that the proposed method achieves highly accurate numerical solutions, even for relatively small values of $N$. The observed errors are minimal and are primarily concentrated near the discontinuity.

In Figure~\ref{fig:3}(b), we fix $N = 2^7$ and $\tau = T / (4N^2)$, and compare the numerical solutions at time $T$ obtained using different numerical algorithms, including \eqref{eq:CN}–\eqref{eq:LRI-1}, and the low-regularity integrator proposed in \cite{ORS2022JEMS} (referred to as \texttt{LRI-2}). The \texttt{LRI-2} method incorporates medium-frequency components into the numerical computation, as described by:
\begin{align}\label{eq:LRI-2}
	u^{n+1}_N=&\tst{i\tau}u^n_N-2i P_{\leq K}\tst{i\tau}\mathcal{J}_1^{\tau}\left(P_{\leq N}\bar{u}^n_N,P_{\leq K^+}u^n_N,P_{\leq N}u^n_N\right)\notag\\
	&-i P_{\leq K}\tst{i\tau}\mathcal{J}_2^{\tau}\left(P_{\leq K}\bar{u}^n_N,P_{\leq N}u^n_N,P_{\leq N}u^n_N\right)
\end{align}
where $K = \mathcal{O}(\tau^{-\frac{5}{8}+})$, and the nonlinear operators $\mathcal{J}_1^{\tau}$ and $\mathcal{J}_2^{\tau}$ are defined in (1.12) and (1.13) of \cite{ORS2022JEMS}.
The results demonstrate that the proposed method provides a more accurate representation of the discontinuous solution while significantly reducing numerical oscillations during computation.

Figures~\ref{fig:3}(c) and (d) illustrate the error convergence with respect to $N$ and CPU time under the same CFL type condition $\tau = T / (4N^2)$. The numerical results indicate that our proposed method significantly improves the convergence order compared to existing methods, increasing it from $\mathcal{O}(N^{-0.5+})$ to $\mathcal{O}(N^{-1.5+})$. Furthermore, under comparable computational costs, the proposed method greatly enhances the accuracy of the numerical solution.

\section{Conclusion}
We have developed a resonance-preserving frequency-splitting (RFS) approach for the numerical approximation of the one-dimensional cubic nonlinear Schr\"odinger equation with low-regularity initial data below $H^1$. The proposed method splits the solution into low- and high-frequency components that evolve in an almost decoupled manner within the numerical scheme, while explicitly retaining the dominant resonant interactions. By preserving these resonance effects, the method avoids the loss of essential high-frequency information and enables enhanced convergence behavior in low-regularity regimes.

We have shown through rigorous analysis that the RFS method achieves a convergence rate of $\tfrac{3}{2}\gamma-\epsilon$ for initial data in $H^\gamma$ with $\gamma \in (0,\tfrac12]$, and a rate of $\tfrac12+\tfrac{\gamma}{2}-\epsilon$ for $\gamma \in (\tfrac12,1]$, recovering near first-order convergence at $\gamma=1$. Notably, over the entire range $\gamma \in (0,1)$, the convergence rate exceeds the regularity index $\gamma$, representing a substantial improvement over existing approaches for low-regularity problems.
We have further proposed a fast implementation such that the additional treatment of high-frequency components does not increase the overall computational cost of the scheme. Numerical experiments fully confirm the theoretical convergence rates and demonstrate the robustness and efficiency of the RFS method across different regularity regimes.

%\pagebreak
\section*{Appendix}
Here we present the details of the bootstrap argument of \eqref{bs:X}--\eqref{bs:Y},
which are based on the following fundamental properties of $ \mathcal{X}([0,T_1])$ and $ \mathcal{Y}([0,T_1])$.
\begin{itemize}
\item
$\mathcal{X}([0,T_1])$ is continuous with respect to $T_1$.
\item
For $T_1\in [t_n,t_{n+1})$, according to \eqref{defY}, $\mathcal{Y}([0,T_1]) = \mathcal{Y}([0,t_n])$.
\item
$\mathcal{Y}([0,T_1])$ has a jump at $T_1=t_{n+1}$.
More precisely, for any $0<\epsilon< \tau$, and $N = \tau^{-\frac12}$, 
\begin{align}\label{dY}\notag
|\mathcal{Y}([0,t_{n+1}]) - \mathcal{Y}([0,t_{n+1}- \epsilon])|
&\le \tau^{\frac16} \| J^{ \gamma-} P_{\le N} u^{n+1}\|_{L^6}
\lesssim \| J^{ \gamma-} u(t_{n+1})\|_{L^2} + \tau^{-\frac \gamma2}\|e(t)\|_{L^\infty_t L_x^2}\\
&\le C_3(1+ \tau^{ \gamma-} \mathcal{X}([0,T_1])) .
\end{align}
\end{itemize}
Note that $C_1, C_2>1$ in \eqref{bs:X}--\eqref{bs:Y}, we set $ \delta_0$ in \eqref{choiceT1-2} such that 
\begin{align*}
4C_2 \delta_0<1.
\end{align*}
Then we prove by induction that the following results hold true for any $T_1\in [0,T_0]$,
\begin{align}\label{arg0}
\mathcal{X}([0,T_1])\le 6C_1,\quad
\mathcal{Y}([0,T_1])\le 4C_2 \delta_0.
\end{align}
The initial case $T_1 = 0$ is trivial.
Assume that \eqref{arg0} holds for $T_1=t_n$.
We aim to prove \eqref{arg0} for $T_1\in (t_n, t_{n+1}]$.
The proof proceeds in two parts. 
For the first part, we consider $T_1\in (t_n,t_{n+1})$ and then by induction hypothesis,
\begin{align}\label{Yest0}
\mathcal{Y}([0,T_1])=\mathcal{Y}([0,t_n])\le 
4C_2 \delta_0<1,\quad T_1\in (t_n,t_{n+1}),
\end{align}
which simplifies \eqref{bs:X} to 
\begin{align*}
\mathcal{X}([0,T_1]) \le C_1\big( 3 
+B( \tau) (\mathcal{X}([0,T_1])^2 + \mathcal{X}([0,T_1])^9)\big).
\end{align*}
Applying a standard bootstrap argument (analogous to \eqref{etres}--\eqref{stdbs1}), we obtain
\begin{align}\label{bsest:XT}
\mathcal{X}([0,T_1]) \le 6C_1,\quad T_1\in (t_n,t_{n+1}).
\end{align}
For the second part, it remains to prove \eqref{arg0} for $T_1 = t_{n+1}$.
By continuity of $ \mathcal{X}([0,T_1])$ at $T_1 = t_{n+1}$, 
it follows from \eqref{bsest:XT} that
\begin{equation*}
\mathcal{X}([0,t_{n+1}]) \le 6C_1.
\end{equation*}
Choosing $ \tau_0$ sufficiently small, 
\eqref{bs:Y} simplifies to 
\begin{align*}
\mathcal{Y}([0,t_{n+1}])\le C_2
\Big[2\delta_0 + \tau^{\gamma-} \mathcal{Y}([0,t_{n+1}])^3\Big].
\end{align*}
Define the auxiliary function
\begin{align*}
g(y) = -y + 2C_2 \delta_0 + C_2 \tau^{ \gamma-} y^3.
\end{align*}
Then for $ \tau\in (0, \tau_0)$ with $ \tau_0$ sufficiently small, we verify:
\begin{align}\label{bs-f0}
&g(0)>0,\quad g(-\infty)<0,\quad g(\infty)>0,\\
&g(4C_2 \delta_0) = -4C_2 \delta_0 + 2C_2 \delta_0 + C_2 \tau^{ \gamma-}(4C_2 \delta_0)^3 \le -2C_2 \delta_0 + C_2 \tau^{ \gamma-} (4C_2 \delta_0)^3< 0,\\
\label{bs-f1}
&g(1+2 C_3) = - (1+2C_3) + 2C_2 \delta_0 + (1+2C_3)^3C_2 \tau^{ \gamma-} < 0.
\end{align}
Thus, from \eqref{bs-f0}--\eqref{bs-f1} and $g$ is a cubic polynomial, we conclude that 
\begin{align*}
\Lambda_g := \{y: y\ge0, g(y)\ge 0\} \subset [0,4C_2 \delta_0) \cup (1+2C_3,\infty).
\end{align*}
Collecting results in \eqref{dY} and \eqref{Yest0}, we obtain
\begin{align*}
\mathcal{Y}([0,t_{n+1}]) &\le 
\mathcal{Y}([0,t_{n+1}- \epsilon]) + |\mathcal{Y}([0,t_{n+1}]) - \mathcal{Y}([0,t_{n+1}- \epsilon])|\\
&\le 1 + C_3(1+ 6C_1\tau^{ \gamma-})\\
&\le 1+2C_3.
\end{align*}
Since $\mathcal{Y}([0,t_{n+1}])\in \Lambda_g$, we conclude that 
\begin{equation*}
\mathcal{Y}([0,t_{n+1}])\le 4C_2 \delta_0.
\end{equation*}
This completes the induction.

\section*{Acknowledgement}
This work was supported in part by the National Natural Science Foundation of China (Grant Nos. 12525111 and 12494544), Research Grants Council of Hong Kong (Grant Nos. PolyU/GRF 15306123 and PolyU/RFS2324-5S03), and a Collaborative Research Project at The Hong Kong Polytechnic University (Project ID: P0038443).

%The first, second and last authors were supported in part by the National Natural Science Foundation of China (Project No.\ 12525111) and the Research Grants Council of Hong Kong (Project No.\ PolyU/GRF~15306123). 
%The work of the third author was supported by the National Natural Science Foundation of China (Project Nos.\ 12494544 and 12171356).

%
%The work of the second author was supported by the Research Grants Council of Hong Kong (Project No.\ PolyU/\allowbreak GRF15306123), National Natural Science Foundation of China (Project No. 12525111).
%The work of the third author was supported by NSFC 12494544 and 12171356.

%This work was supported by the Research Grants Council of Hong Kong (Project No. PolyU/GRF15306123).

%\vskip 25pt

\end{document}